\documentclass[final,onefignum,onetabnum,dvipsnames]{siamart251216}
\usepackage{graphicx}
\usepackage{amsmath, amssymb, mathtools}
\usepackage{svg}
\usepackage[dvipsnames]{xcolor}
\usepackage{algorithm}
\usepackage{algpseudocode}
\usepackage{comment}

\newsiamthm{property}{Property}
\newsiamremark{remark}{Remark}
\newsiamthm{assumption}{Assumption}

\crefname{property}{Property}{Properties}
\crefname{corollary}{Corollary}{Corollaries}
\crefname{lemma}{Lemma}{Lemmas}
\crefname{remark}{Remark}{Remarks}
\crefname{theorem}{Theorem}{Theorems}
\crefname{algorithm}{Algorithm}{Algorithms}
\crefname{definition}{Definition}{Definitions}
\crefname{assumption}{Assumption}{Assumptions}
\crefname{figure}{Figure}{Figures}
\crefname{appendix}{appendix}{appendices}

\numberwithin{equation}{section}
\numberwithin{theorem}{section}
\numberwithin{algorithm}{section}

\DeclareMathOperator{\argmin}{argmin}
\newcommand{\dbar}[1]{\overline{\overline{#1}}}

\headers{Computing invariant subspaces of skew-symmetric matrices}{Simon Mataigne}

\title{Computing invariant subspaces of skew-symmetric matrices with Riemannian optimization\thanks{Submitted to the editors.\funding{Simon Mataigne is a Research fellow of the Fonds de la Recherche Scientifique - FNRS. This work was supported by the Fonds de la Recherche Scientifique - FNRS under Grant no.~T.0001.23. Computational resources have been provided by the Consortium des Équipements de Calcul Intensif (CÉCI), funded by the Fonds de la Recherche Scientifique de Belgique (F.R.S.-FNRS) under Grant no.~2.5020.11 and by the Walloon Region.}}}

\author{Simon Mataigne\thanks{ICTEAM Institute, UCLouvain, Louvain-la-Neuve, Belgium (\email{simon.mataigne@uclouvain.be}).}}

\usepackage{amsopn}

\ifpdf
\hypersetup{
  pdftitle={Computing invariant subspaces of skew-symmetric matrices via Riemannian optimization},
  pdfauthor={Simon Mataigne}
}
\fi
\begin{document}
\maketitle
\begin{abstract}
	This paper presents a Riemannian optimization approach for computing the invariant subspace associated with the $2r$ eigenvalues of largest modulus of a real skew-symmetric matrix, which yields a solution for a best low-rank approximation. We introduce an objective function defined on the quotient of the Stiefel manifold by the group of orthogonal and symplectic matrices. We derive geometric tools for the quotient manifold, such as the Riemannian metric and retractions. We analyze the Riemannian gradient and Hessian of the objective function to characterize the stationary points. We also propose an alternative approach based on the optimization of the nuclear norm, defined on the Grassmann manifold. We compare the Riemannian approach with classical methods from numerical linear algebra, such as the block power method, LOBPCG, and the implicitly restarted Lanczos method. In a multithreaded setting, we show that the proposed Riemannian optimization techniques are competitive and can outperform these methods.
\end{abstract}
\section{Introduction}

This paper considers the problem of computing the invariant subspace associated with the $2r$ eigenvalues of largest modulus of a real skew-symmetric matrix $\Omega$. Skew-symmetric matrices and their eigenvalue problems arise in many applications, such as conservative dynamical systems~\cite{DucrosEtAl2000,Tadmor1984,SvardNordstrom2014,Gassner2013}, the spectral analysis of oriented graphs~\cite{Wong16skewrank,Guo17adjacency,Cavers12Skew}, partial differential equations~\cite{Penke20Bethe,Shao2016BetheSalpeter}, and Riemannian geometry with orthogonality constraints~\cite{Edelman98geometry,Iserles2000Liegroups,absil2008optimization}.

The eigenvalue problem of skew-symmetric matrices admits several favorable properties for numerical computations: the eigenvalues occur in conjugate pairs of purely imaginary numbers, and the eigenvectors form an orthonormal basis. Consequently, computing the eigenvalues and eigenspaces is a backward-stable problem~\cite{Higham2008}. Several methods exist to compute the full eigenvalue decomposition of a skew-symmetric matrix~\cite{WardGray78, Penke20Bethe, Paardekooper1971, Hacon1993jacobi, Mataigne2026Skew}. However, for large, often sparse, $n\times n$ matrices, the $\mathcal{O}(n^3)$ computational complexity of these methods is prohibitive, and sparsity is usually difficult or impossible to exploit effectively.

To address this limitation, one can compute only a few eigenvalues and the associated invariant subspace. Since $\mathrm{i}\Omega$ is Hermitian, it is possible to use methods such as LOBPCG~\cite{knyazev2001lobpcg}, the implicitly restarted Lanczos method from \href{https://arpack.julialinearalgebra.org/stable/}{\texttt{Arpack.jl}}~\cite{lehoucq1998arpack}, or Riemannian optimization techniques~\cite{absil2008optimization}. However, the Hermitian-matrix approach requires complex arithmetic and is not optimized for real skew-symmetric matrices. An implicitly restarted Lanczos algorithm for skew-symmetric matrices was proposed in~\cite{HuangJia2024}, but no performant open-source implementation, comparable to \href{https://arpack.julialinearalgebra.org/stable/eigs/}{$\mathtt{eigs}$}, is available.

In this paper, we propose a tailored optimization problem on the quotient manifold of the Stiefel manifold by the group of orthogonal and symplectic matrices. We derive the Riemannian geometry of the manifold and  analyze the Riemannian gradient and Hessian. This makes it possible to use first- and second-order optimization algorithms, such as Riemannian trust-region methods~\cite{Absil2007rtr}. We also propose an alternative approach defined on the Grassmann manifold that optimizes an objective function based on the nuclear norm.
The computational complexity per iteration of these methods is $\mathcal{O}(n^2r)$ for dense matrices and $\mathcal{O}(n_{\mathrm{nz}}r + nr^2)$ for sparse matrices with $n_\mathrm{nz}$ nonzero entries. We demonstrate the performance of Riemannian optimization techniques through numerical experiments on dense and sparse matrices. We assume that the reader is familiar with standard results of Riemannian optimization, including quotient manifolds and Riemannian trust-region methods. For a comprehensive introduction to these topics, we refer the reader to~\cite{absil2008optimization,Boumal2023Introduction}.

\paragraph{Organization} The paper is organized as follows. In \cref{sec:preliminaries}, we recall useful notions from the skew-symmetric eigenvalue problem and matrix manifolds. We then introduce the optimization problem in \cref{sec:optimization_problem} and derive the quotient geometry of the Stiefel manifold by the orthogonal symplectic group in \cref{sec:geometry}. In \cref{sec:riemannian_optimization}, we design Riemannian optimization algorithms to compute the dominant invariant subspace of a skew-symmetric matrix. In \cref{sec:nuclear_norm}, we present the alternative approach on the Grassmann manifold. Finally, in \cref{sec:numerical_experiments}, we test the different methods through numerical experiments.
\paragraph{Reproducibility} An implementation of the methods, as well as the code to reproduce all experiments presented in this paper, is available at \url{https://github.com/smataigne/SkewOptimize.jl}.
\paragraph{Notation} The set of $n\times n$ skew-symmetric matrices is denoted by $$\mathrm{Skew}(n)\coloneq \{\Omega \in \mathbb{R}^{n\times n}\ | \ \Omega = - \Omega^\top\}.$$ 
We also use the notation $\mathfrak{so}(n)$ when it emphasizes that $\mathrm{Skew}(n)$ is the Lie algebra of the special orthogonal group $\mathrm{SO}(n)$. $I_n$ denotes the $n\times n$ identity matrix. The Frobenius norm of a matrix $A\in\mathbb{R}^{m\times n}$ is denoted by $\|A\|_\mathrm{F}^2 =\langle A, A \rangle_\mathrm{F}= \mathrm{tr}(A^\top A)$.
 The orthogonal group of $n\times n$ matrices is denoted by $\mathrm{O}(n)$. The Stiefel manifold of orthonormal $2r$-frames in $\mathbb{R}^n$ is 
\begin{equation*}
	\mathrm{St}(n,2r)\coloneq \{V\in\mathbb{R}^{n\times 2r}\ | \ V^\top V = I_{2r}\}.
\end{equation*}
Given $V\in \mathrm{St}(n,2r)$, the matrix $V_\perp\in \mathrm{St}(n,n-2r)$ denotes an orthogonal complement such that $[V\ V_\perp]\in\mathrm{O}(n)$. The orthogonal projector onto the orthogonal complement of $\mathrm{span}(V)$ is denoted by $\Pi = I_n - VV^\top$. The notation
$\oplus$ denotes the direct sum of matrices, i.e., 
$A\oplus B = \left[\begin{smallmatrix} A & 0 \\ 0 & B \end{smallmatrix}\right],$
and $\otimes$ denotes the Kronecker product. The matrix $J_{2}$ is defined by $J_2 = \begin{bmatrix} 0 & -1 \\ 1 & 0 \end{bmatrix}$ and $J = J_2\otimes I_r = \begin{bmatrix} 0 & -I_r \\ I_r & 0 \end{bmatrix}$.
\section{Preliminaries}\label{sec:preliminaries} 
This section presents some preliminary definitions and properties of skew-symmetric matrices in \cref{sec:skew_symmetric_matrices} and matrix manifolds in \cref{sec:stiefel_and_grassmann}.
\subsection{Skew-symmetric matrices}\label{sec:skew_symmetric_matrices}
The spectral decomposition that best suits skew-symmetric matrices from a theoretical and computational point of view is the \emph{real spectral decomposition}, recalled below.\footnote{In comparison, the eigenvalue decomposition introduces complex arithmetic that obscures the interpretation of $\Omega$ as a real operator, while the singular value decomposition loses the structure of the invariant subspaces.} 

\begin{lemma}[{Real Spectral Decomposition (RSD)}]\label{lem:rsd_skew_symmetric}
	For every $\Omega\in\mathrm{Skew}(n)$, $m \coloneq \lfloor \frac{n}{2}\rfloor$, there exists $Q\in\mathrm{O}(n)$ and a nonnegative diagonal matrix $\Sigma\in\mathbb{R}^{m\times m}$, with decreasing diagonal entries, such that, if $n$ is even, then
	\begin{equation*}
		\Omega =Q (J_2\otimes \Sigma)Q^\top = Q\begin{bmatrix}
		0&-\Sigma\\
		\Sigma&0
		\end{bmatrix}Q^\top,
	\end{equation*}
	and if $n$ is odd, $\Omega = Q((J_2\otimes \Sigma) \oplus 0_{1\times 1})Q^\top$. 
\end{lemma} 

The diagonal matrix of the eigenvalues of $\Omega$ is $\left[\begin{smallmatrix}\mathrm{i}\Sigma&0\\ 0&-\mathrm{i}\Sigma\end{smallmatrix}\right]$ and the (unordered) diagonal matrix of the singular values is $\left[\begin{smallmatrix}\Sigma&0\\ 0&\Sigma\end{smallmatrix}\right]$. Instead of referring to ``the eigenvalues of largest modulus'', we shall often refer to the ``largest singular values'' of $\Omega$ in the sequel, and it should always be understood that they are trivially related. \cref{def:dominant_invariant_subspace} gives a precise definition of the dominant invariant subspace of a skew-symmetric matrix, the main object of interest in this paper.

\begin{definition}[{Dominant invariant subspace}]\label{def:dominant_invariant_subspace}
	Let $n\geq 2r$, $\Omega\in\mathrm{Skew}(n)$, $V^\star\in\mathrm{St}(n,2r)$, and $\Pi^\star\coloneq I - V^\star V^{\star\top}$. The matrix $V^\star$ spans the \emph{dominant invariant subspace} of $\Omega\in\mathrm{Skew}(n)$ if and only if the singular values of $\Omega_\parallel^\star\coloneq V^{\star\top}\Omega V^\star$ are the $2r$ largest singular values of $\Omega$ and if all singular values of $\Pi^\star \Omega \Pi^\star$ are strictly smaller than the smallest singular value of $\Omega_\parallel^\star$.
\end{definition}

Throughout this paper, we assume that \cref{ass:non_degenerate} holds, which is necessary and sufficient for $\Omega$ to have a dominant invariant subspace.

\begin{assumption}\label[assumption]{ass:non_degenerate}
	Let $n\geq 2r$ and $\Omega \in\mathrm{Skew}(n)$. If $n> 2r$, the $2r$-th singular value of the matrix $\Omega$ is strictly larger than its $(2r+1)$-st singular value. If $n=2r$, the matrix $\Omega$ is non-singular.
\end{assumption}

If \cref{ass:non_degenerate} is not satisfied for a chosen $r$, then $r$ should be either increased or decreased for the theoretical results of this paper to hold, but also for the problem to be meaningful. By the Eckart-Young theorem~\cite[Thm.~2.4.8]{golub2013matrix}, if $V^\star$ spans the dominant invariant subspace of $\Omega$, then the best rank-$2r$ approximation of $\Omega$ in the Frobenius norm is 
\begin{equation}\label{eq:best_approximation}
		V^\star (V^{\star\top} \Omega V^\star) V^{\star\top} = \argmin_{\mathrm{rank}(\widehat{\Omega}) = 2r} \|\Omega - \widehat{\Omega}\|_\mathrm{F}^2.
	\end{equation}
A best low-rank approximation can be used for structure-preserving integration of systems of ODEs of the form $\frac{\mathrm{d}x(t)}{\mathrm{d}t} = \Omega(t, x(t)) x(t)$ or $\frac{\mathrm{d}\Omega(t)}{\mathrm{d}t} =F(\Omega(t))$. 
In particular, if $\Omega(t, x(t))\eqcolon\Omega$ is constant over time and $\Omega\approx V\breve{\Omega}V^\top$, then $\exp(\Omega)\approx \exp(V\breve{\Omega}V^\top)= I_n + V(\exp(\breve{\Omega}) - I_{2r})V^\top$.

In the next subsection, we recall some fundamentals of the Stiefel and Grassmann manifolds, which are central to this paper.

\subsection{The Stiefel and Grassmann manifolds}\label{sec:stiefel_and_grassmann}
Subspaces of dimension $2r$ in $\mathbb{R}^n$ are represented by the spans of $n\times 2r$ matrices. For  numerical stability, it is preferable to use semi-orthogonal bases, that is, elements of the Stiefel manifold. The Stiefel manifold $\mathrm{St}(n,2r)$ is a smooth embedded submanifold of $\mathbb{R}^{n\times 2r}$ and its tangent space at $V\in\mathrm{St}(n,2r)$ is given by
\begin{align*}
	T_V\mathrm{St}(n,2r) &= \{\Delta\in\mathbb{R}^{n\times 2r}\ | \ V^\top \Delta + \Delta^\top V = 0\}\\
	&=\{ VA+V_\perp B\ | \ A\in\mathfrak{so}(2r),\ B\in\mathbb{R}^{(n-2r)\times 2r}\}.	
\end{align*}
We consider the Stiefel manifold $\mathrm{St}(n,2r)$ endowed with the family of Riemannian metrics introduced in~\cite{hueper2021lagrangian}, parameterized by $\beta > 0$ in \cite{absil2025injectivity,Mataigne2025efficient,Mataigne2026bounds}. For every $\Delta_\mathrm{a},\Delta_\mathrm{b}\in T_V\mathrm{St}(n,2r)$ represented in the form $\Delta_{\mathrm{a},\mathrm{b}}=VA_{\mathrm{a},\mathrm{b}} + V_\perp B_{\mathrm{a},\mathrm{b}}$, the $\beta$-metric is defined by
\begin{equation}\label{eq:stiefel_metric}
	\overline{g}_V^\beta(\Delta_\mathrm{a},\Delta_\mathrm{b}) = \beta \mathrm{tr}(A_\mathrm{a}^\top A_\mathrm{b}) + \mathrm{tr}(B_\mathrm{a}^\top B_\mathrm{b}).
\end{equation}
For $\beta = 1/2$, we recover the canonical metric $\overline{g}^\mathrm{c}$ obtained from the identification of $\mathrm{St}(n,2r)$ with the quotient manifold $\mathrm{O}(n)/\mathrm{O}(n-2r)$~\cite{Edelman98geometry}. For $\beta\neq \frac12$, the Stiefel manifold is also isomorphic to the quotient manifold $\mathrm{O}(n) \times \mathrm{O}(2r)/\mathrm{O}(2r)\times \mathrm{O}(n-2r)$~\cite{absil2025injectivity,hueper2021lagrangian}. In particular, for $\beta = 1$, the Stiefel manifold is an embedded submanifold of $\mathbb{R}^{n\times 2r}$ endowed with the standard Euclidean metric: $\overline{g}_V^\mathrm{e}(\Delta_\mathrm{a},\Delta_\mathrm{b})= \langle \Delta_\mathrm{a}, \Delta_\mathrm{b} \rangle_\mathrm{F} = \mathrm{tr}(\Delta_\mathrm{a}^\top \Delta_\mathrm{b})$.

The set of all subspaces of dimension $2r$ in $\mathbb{R}^n$ is obtained by taking the quotient of the Stiefel manifold by the orthogonal group. Let $[V]_\mathrm{eq}^\mathrm{Gr}\coloneq\{VR\ | \ R\in\mathrm{O}(2r)\}$. The Grassmann manifold $\mathrm{Gr}(n,2r)$ viewed as a quotient manifold~\cite{Bendokat2024} is
\begin{equation*}
	\mathrm{Gr}(n,2r)\coloneq \{ [V]_\mathrm{eq}^\mathrm{Gr} \ | \ V \in \mathrm{St}(n,2r) \}\simeq \mathrm{St}(n,2r)/\mathrm{O}(2r) .
\end{equation*}
Riemannian optimization on the Grassmann manifold is done through its \emph{lift} to the Stiefel manifold. Consider a representative $V\in [V]_\mathrm{eq}^\mathrm{Gr}$, then the \emph{horizontal space} $\mathcal{H}_V^\mathrm{Gr}\subseteq T_V\mathrm{St}(n,2r)$ is
\begin{equation*}
	\mathcal{H}_V^\mathrm{Gr} = \{ \Delta \in T_V\mathrm{St}(n,2r) \ | \ \Delta^\top V = 0 \}=\{ V_\perp B\ | \ B\in\mathbb{R}^{(n-2r)\times 2r}\}.
\end{equation*}
By construction, $\mathcal{H}_V^\mathrm{Gr}$ is isometric to the abstract tangent space $T_{[V]_\mathrm{eq}^\mathrm{Gr}}\mathrm{Gr}(n,2r)$. Restricted to $\mathcal{H}_V^\mathrm{Gr}$, all the $\beta$-metrics from \eqref{eq:stiefel_metric} coincide and correspond to the canonical metric of the Grassmann manifold.
The Grassmann manifold can also be viewed as a submanifold of $\mathbb{R}^{n\times n}$ equipped with the Euclidean metric if points are identified with orthogonal projectors of rank $2r$:
\begin{equation*}
	\mathrm{Grass}(n,2r)\coloneq \{P\in\mathbb{R}^{n\times n}\ | \ P^\top = P,\ P^2 = P,\ \mathrm{rank}(P) = 2r\}.
\end{equation*}
It is well-known that $\mathrm{Gr}(n,2r)\simeq\mathrm{Grass}(n,2r)$ under the bijection $[V]_\mathrm{eq}^\mathrm{Gr}\mapsto VV^\top$~\cite{Bendokat2024}.

\section{Trace optimization for computing invariant subspaces}\label{sec:optimization_problem}
The trace optimization approach is a classical technique in Riemannian optimization and numerical linear algebra, see, e.g., \cite{NgoBellalijSaad2012TraceRatio,SamehWisniewski1982TraceMinimization,Kokiopoulou2011trace,absil2008optimization,LiuWangWang2015Maximization,Li2026, peng2026generalizedquadraticmatrixmanifolds}. To compute the dominant invariant subspace of a symmetric positive definite matrix $H$, one must find $[V]_\mathrm{eq}^\mathrm{Gr}\in \mathrm{Gr}(n,2r)$ that maximizes the objective function $\mathrm{tr}(V^\top H V)$. However, this approach fails for skew-symmetric matrices since $\mathrm{tr}(V^\top \Omega V) = 0$ for all $V\in\mathrm{St}(n,2r)$.
A candidate remedy to this problem is to maximize $\mathrm{tr}(V^\top\Omega^\top\Omega V)$ since $\Omega$ and $\Omega^\top\Omega$ share the same dominant invariant subspaces. The caveat is that the condition number of $\Omega^\top \Omega$ is the square of that of $\Omega$, which slows down optimization methods and increases the sensitivity to numerical errors.

An ansatz (at this stage) to restore the nonzero diagonal is to multiply $V^\top \Omega V$ from the right by $-J$. Indeed, if $V^\star$ is an appropriate column subset selection of the spectral basis $Q$, we have
\begin{equation*}
	V^{\star\top}\Omega V^\star = \begin{bmatrix}
		0&-\Sigma_r\\
		\Sigma_r&0
	\end{bmatrix},\quad \text{and thus,}\quad -V^{\star\top}\Omega V^\star J = \begin{bmatrix}
		\Sigma_r&0\\
		0&\Sigma_r
	\end{bmatrix}.
\end{equation*}
The new approach for skew-symmetric matrices is to maximize the smooth objective function
\begin{equation}\label{eq:quotient_optimization}
	\max_{V\in\mathrm{St}(n,2r)} -\frac12 \mathrm{tr}(V^\top\Omega V J)\eqcolon \overline{f}(V).
\end{equation}
The theoretical justification for using \eqref{eq:quotient_optimization} is given in \cref{sec:riemannian_optimization}, based on the analysis of the stationary points of $\overline{f}$. 

The function $\overline{f}$ is invariant under the action of a subgroup of $\mathrm{O}(2r)$ that preserves the symplectic structure $J$:
\begin{equation*}
	\mathrm{OSp}(2r) \coloneq \{M\in\mathrm{O}(2r)\ | \ MJM^\top = J\}.
\end{equation*}
$\mathrm{OSp}(2r)$ is called the \emph{ortho-symplectic group}~\cite{DopicoJohnson2009}. It is a Lie subgroup of $\mathrm{O}(2r)$, hence it is a smooth manifold, and it is also isomorphic to the set of $r\times r$ unitary matrices:
\begin{equation*}
M \in \mathrm{OSp}(2r) \quad \iff \quad M = \begin{bmatrix}
	\Im(U)&-\Re(U)\\
	\Re(U)&\Im(U)
	\end{bmatrix},\quad U\in\mathrm{U}(r),
\end{equation*}
where $\Re(U)$ and $\Im(U)$ denote the real and imaginary parts of $U$, respectively. Therefore, the Lie algebra $\mathfrak{osp}(2r)$ is the set of skew-symmetric Hamiltonian matrices:
 \begin{equation*}
	\mathfrak{osp}(2r) = \{\breve{\Omega} \in\mathfrak{so}(2r)\ | \ \breve{\Omega} J = J\breve{\Omega}\} = \left\{\begin{bmatrix}
	\breve{\Omega}_{\mathrm{a}}&-H\\
	H& \breve{\Omega}_{\mathrm{a}}
	\end{bmatrix} \in\mathfrak{so}(2r)\ | \  H = H^\top \right\}.
\end{equation*}
Since $\overline{f}(V) = \overline{f}(VM)$ for every $M\in\mathrm{OSp}(2r)$, the problem \eqref{eq:quotient_optimization} should identify points belonging to the same equivalence class $[V]_\mathrm{eq} \coloneq \{VM \ | \ M\in\mathrm{OSp}(2r)\}$. This yields the quotient manifold
\begin{equation}\label{eq:quotient_manifold}
	\mathrm{St}(n,2r)/\mathrm{OSp}(2r)\coloneq \{[V]_\mathrm{eq} \ | \ V\in\mathrm{St}(n,2r)\}.
\end{equation}
In the rest of this paper, we use the shorthand notation $\mathrm{St/OSp}(n,2r)$ for the quotient manifold~\eqref{eq:quotient_manifold}. We analyze the quotient geometry of $\mathrm{St/OSp}(n,2r)$ in \cref{sec:geometry}. Based on these results, we design optimization algorithms for the problem \eqref{eq:quotient_optimization} in \cref{sec:riemannian_optimization}.

\begin{remark}
The theoretical guarantees offered by exploiting the quotient geometry in Riemannian optimization are well known; see, e.g., \cite[Chap.~9]{Boumal2023Introduction}. Typically, the stationary points of the quotient problem are isolated, and the Riemannian Hessian is negative definite at local maxima and positive definite at local minima. The practical gains are often less clear because algorithms that ignore the quotient structure can behave well. Notably, it has been shown that Riemannian trust-region methods can maintain superlinear convergence rates when the Hessian is semidefinite~\cite[Sec.~5]{RebjockBoumal2025}. Nonetheless, as argued in~\cite[p.~209]{Boumal2023Introduction}, understanding the geometry of the quotient offers ``many conceptual (and aesthetic) advantages'' when studying the algorithms, even when they do not take advantage of the quotient structure.
\end{remark}
\section{Riemannian geometry of the quotient manifold}\label{sec:geometry}
This section derives the geometry of the quotient manifold $\mathrm{St/OSp}(n,2r)$ and formulas for classical tools such as the tangent bundle and the Riemannian metric. In \cref{sec:embedded_submanifold}, we also present a different view of this quotient manifold as an embedded submanifold of~$\mathbb{R}^{n\times n}$.
\begin{figure}
	\centering
	\includegraphics[width = 0.6\textwidth]{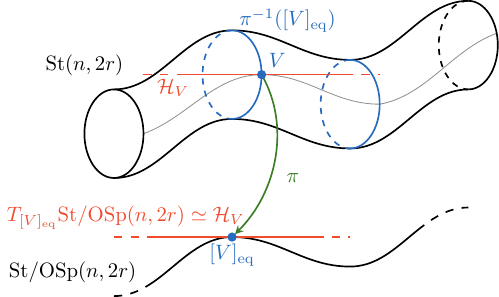}
	\caption{Conceptual illustration of the quotient manifold $\mathrm{St/OSp}(n,2r)$ obtained from the Riemannian submersion $\pi$. Inspired by the Grassmann manifold visualization of~\cite[Fig.~1]{Bendokat2024}.}
	\label{fig:quotient_manifold}
\end{figure}
\subsection{The quotient manifold $\mathrm{St/OSp}(n,2r)$}\label{sec:quotient_manifold} 
Consider the canonical projection  
\begin{equation*}
	\pi:\mathrm{St}(n,2r)\rightarrow \mathrm{St/OSp}(n,2r):V\mapsto [V]_\mathrm{eq}.
\end{equation*}
Since $\mathrm{OSp}(2r)$ is a compact Lie group acting on $\mathrm{St}(n,2r)$, by \cite[Prop.~21.7]{lee2012introduction}, every orbit $\pi^{-1}([V]_\mathrm{eq})$ is an embedded submanifold of $\mathrm{St}(n,2r)$, called a \emph{fiber}~\cite[Sec.~5.1.1]{Guigui2023}. Therefore, every $V\in \pi^{-1}([V]_\mathrm{eq})$ admits a tangent space $\mathcal{V}_V \coloneq T_V\pi^{-1}([V]_\mathrm{eq}) = \ker(\mathrm{D}\pi(V)) $, called the \emph{vertical space} at $V$. Since the Lie algebra of $\mathrm{OSp}(2r)$ is $\mathfrak{osp}(2r)$, we have
\begin{equation*}
	\mathcal{V}_V = \{ V\breve{\Omega}\ | \ \breve{\Omega}\in\mathfrak{osp}(2r)\}.
\end{equation*}
The orthogonal complement to $\mathcal{V}_V$ with respect to the metric $\overline{g}^\beta$ is the \emph{horizontal space} $\mathcal{H}_V$:
\begin{align*}
	\mathcal{H}_V &=\{ \overline{\xi}\in T_V\mathrm{St}(n,2r)\ | \ g_V^\beta(\overline{\xi}, \overline{\zeta}) = 0 \text{ for all } \overline{\zeta} \in \mathcal{V}_V\} \\
	 &= \{\overline{\xi}\in T_V\mathrm{St}(n,2r)\ | \ \overline{\xi} = VA + V_\perp B,\ A\in\mathfrak{osp}(2r)^\perp,\ B\in\mathbb{R}^{(n-2r)\times 2r}\},
\end{align*}
where $\mathfrak{osp}(2r)^\perp$ is the set of skew-symmetric skew-Hamiltonian matrices:
\begin{equation*}
	\mathfrak{osp}(2r)^\perp = \{A\in\mathfrak{so}(2r)\ | \ A J =  - JA\}= \left\{\begin{bmatrix}
	A_\mathrm{a}&A_\mathrm{b}\\
	A_\mathrm{b} & -A_\mathrm{a}
	\end{bmatrix}\ | \  A_\mathrm{a}, A_\mathrm{b}\in\mathfrak{so}(r)\right\}.
\end{equation*}
By construction, we obtain the direct sum
\begin{equation}\label{eq:direct_sum}
	T_V\mathrm{St}(n,2r) = \mathcal{V}_V \oplus \mathcal{H}_V =  \ker(\mathrm{D}\pi(V))\oplus  \mathcal{H}_V.
\end{equation}
The group $\mathrm{OSp}(2r)$ acts freely on $\mathrm{St}(n,2r)$, thus by \cite[Thm.~21.10]{lee2012introduction}, $\mathrm{St/OSp}(n,2r)$ is a smooth manifold and $\pi$ is a smooth submersion. This means that the linear map $\mathrm{D}\pi(V)|_{\mathcal{H}_V}:\mathcal{H}_V\rightarrow T_{\pi(V)}\mathrm{St/OSp}(n,2r)$ is a bijection.
Hence, every $\overline{\xi}\in \mathcal{H}_V$ is the unique horizontal lift of an abstract vector $\xi\in T_{\pi(V)}\mathrm{St/OSp}(n,2r)$ such that $\mathrm{D}\pi(V)[\overline{\xi}] = \xi$. To conclude the construction of the Riemannian submersion structure, it remains to show that the metric $\overline{g}_V^\beta(\overline{\xi}_\mathrm{a}, \overline{\xi}_\mathrm{b})$ does not depend on the choice of the lift $V$. To this end, we show \cref{lem:horizontal_lift}.
\begin{lemma}\label{lem:horizontal_lift}
	 Let $\overline{\xi}_V\in\mathcal{H}_V$ and $\overline{\xi}_{VM}\in\mathcal{H}_{VM}$ be horizontal lifts at $V$ and $V M$ respectively of the same vector $\xi\in T_{\pi(V)}\mathrm{St/OSp}(n,2r)$. Then,
	 \begin{equation*}
	 	\overline{\xi}_{VM} = \overline{\xi}_V M.
	 \end{equation*}
\end{lemma}
\begin{proof}
Let $\nu_M(V) = VM$ for $M\in\mathrm{OSp}(2r)$. It follows that $\pi \circ \nu = \pi$ and  $\mathrm{D}\nu_M(V)[\overline{\xi}] = \overline{\xi}M$. Then, by the chain rule, we have
\begin{align*}
	\xi &= \mathrm{D}\pi(V)[\overline{\xi}_V] = \mathrm{D}\pi(\nu_M(V))[\mathrm{D}\nu_M(V)[\overline{\xi}_{V}]] = \mathrm{D}\pi(VM)[\overline{\xi}_{V}M].
\end{align*}
Moreover, by definition of the horizontal lift, we also have $\xi = \mathrm{D}\pi(VM)[\overline{\xi}_{VM}]$. Since the linear operator $\mathrm{D}\pi(VM)|_{\mathcal{H}_{VM}}$ is a bijection, it follows that $\overline{\xi}_{VM} = \overline{\xi}_V M$. 
\end{proof}
By \cref{lem:horizontal_lift} and the definition of the $\beta$-metric from \eqref{eq:stiefel_metric}, for all $\overline{\xi}_\mathrm{a}, \overline{\xi}_\mathrm{b}\in \mathcal{H}_V$, we have
\begin{equation*}
	\overline{g}_{VM}^\beta(\overline{\xi}_\mathrm{a}M,\overline{\xi}_\mathrm{b}M)=\overline{g}_V^\beta(\overline{\xi}_\mathrm{a},\overline{\xi}_\mathrm{b})\quad \text{for all } M\in \mathrm{OSp}(2r).
\end{equation*}
The metric $\overline{g}$ is thus invariant under the action of $\mathrm{OSp}(2r)$. By \cite[Prop.~5.1.2]{Guigui2023}, the unique metric $g$ on $\mathrm{St/OSp}(n,2r)$ such that $\pi$ is a Riemannian submersion is the quotient metric
\begin{equation*}
	g_{\pi(V)}^\beta(\xi_\mathrm{a},\xi_\mathrm{b}) = \overline{g}_V^\beta(\overline{\xi}_\mathrm{a},\overline{\xi}_\mathrm{b}), \quad \text{for all } \xi_\mathrm{a},\xi_\mathrm{b}\in T_{\pi(V)}\mathrm{St/OSp}(n,2r).
\end{equation*}
In view of the identification of $T_{\pi(V)}\mathrm{St/OSp}(n,2r)$ with $\mathcal{H}_V$, we can conclude that
\begin{align*}
	\dim(\mathrm{St/OSp}(n,2r))   = 2r(n-2r) + r(r-1)=r(2n - 3r - 1).
\end{align*}


\subsection{Geodesics, retractions and projections}
The Riemannian submersion $\pi$ yields a direct formula for the geodesics in $\mathrm{St/OSp}(n,2r)$ in terms of the geodesics in $\mathrm{St}(n,2r)$~\cite[Thm.~5.1.1]{Guigui2023}. For every $\xi\in T_{\pi(V)}\mathrm{St/OSp}(n,2r)$ and its unique horizontal lift $\overline{\xi}\in \mathcal{H}_V$, the Riemannian exponential is
\begin{equation*}
	\mathrm{Exp}_{\pi(V)}(\xi) = \pi\left(\mathrm{Exp}_V(\overline{\xi})\right).
\end{equation*}
The Riemannian exponential of the Stiefel manifold under the $\beta$-metrics is well-known~\cite{zimmermann2022,Mataigne2025efficient}. However,  for optimization algorithms, retractions are often preferred over the Riemannian exponential.

A retraction $\mathrm{retr}_{\pi(V)}(\xi)$ is obtained by composing the canonical projection $\pi$ with a suitable retraction $\overline{\mathrm{retr}}_V(\overline{\xi})$~\cite[Prop.~4.1.3]{absil2008optimization}. The composition $\pi \circ \overline{\mathrm{retr}}_V$ needs to be independent of the lift $V$. Therefore, for all $M\in\mathrm{OSp}(2r)$ and $\overline{\xi}_V\in \mathcal{H}_V$, it must hold that
\begin{equation}\label{eq:compatible_retr}
	\pi\circ\overline{\mathrm{retr}}_{VM}(\overline{\xi}_V M) = \pi\circ\overline{\mathrm{retr}}_V(\overline{\xi}_V).
\end{equation}
The QR-based retraction $\overline{\mathrm{retr}}_V(\overline{\xi}_V) = \mathrm{qf}(V+\overline{\xi}_V)$ \emph{does not satisfy this property}, but the polar-based retraction $\overline{\mathrm{retr}}_V(\overline{\xi}_V) = (V+\overline{\xi}_V)(I_{2r} + \overline{\xi}_V^\top \overline{\xi}_V)^{-1/2}$ does. In the experiments of this paper, we always use the polar-based retraction.

If $\beta=1$, the total space $\mathrm{St}(n,2r)$ is an embedded submanifold of $\mathbb{R}^{n\times 2r}$ with the Euclidean metric. This particular case is convenient for Riemannian optimization. The orthogonal projection of a vector $Z\in \mathbb{R}^{n\times 2r}$ onto the horizontal space $\mathcal{H}_V$ is given by
\begin{equation*}
	\mathrm{Proj}_{\mathcal{H}_V}(Z) = \frac12 V \mathrm{skew}(V^\top Z + J(V^\top Z) J) + (I_n-VV^\top)Z.
\end{equation*}
In \cref{sec:riemannian_optimization}, we use the Euclidean metric ($\beta=1$) for Riemannian optimization.
\subsection{The quotient geometry as a submanifold of the Euclidean space}\label{sec:embedded_submanifold}

Similarly to the Grassmann manifold with projection matrices, it is instructive to know that the quotient geometry of \cref{sec:quotient_manifold} can be represented as a submanifold of $\mathbb{R}^{n\times n}$. In this embedding, points and tangent vectors of the manifold admit an explicit representation in the Euclidean space. Computational costs, however, favor the quotient geometry of \cref{sec:quotient_manifold}.

Consider the set of skew-symmetric matrices of rank $2r$ with unit singular values:
\begin{align}
	\nonumber
	\mathrm{SkewProj}(n,2r)&\coloneq \{P\in\mathbb{R}^{n\times n}\ | \ P^\top = -P, \ P^3 = -P,\ \mathrm{rank}(P) = 2r\}\\
	\label{eq:Gr_as_VJVt}
	&= \{ VJV^\top \ | \ V\in\mathrm{St}(n,2r)\}.
\end{align}
The equality of the two sets above is a consequence of \cref{lem:rsd_skew_symmetric}. The geometry of the manifold $\mathrm{SkewProj}(n,2r)$ can be obtained using the approach of \cite[Sec.~4.4]{Guigui2023}. Let us consider the smooth Lie group action $\sigma$~\cite[Def.~4.4.1]{Guigui2023} given by
\begin{equation*}
	\sigma: \mathrm{O}(n)\times \mathrm{SkewProj}(n,2r)\rightarrow \mathrm{SkewProj}(n,2r): (Q,P)\mapsto QPQ^\top\eqcolon\sigma_P(Q).
\end{equation*}
Let $\breve{J} \coloneq \left[\begin{smallmatrix} J & 0 \\ 0 & 0_{n-2r} \end{smallmatrix}\right] = J\oplus 0_{n-2r}$. By \eqref{eq:Gr_as_VJVt}, the set $\mathrm{SkewProj}(n,2r)$ is the orbit $\sigma(\mathrm{O}(n),\breve{J})$, and thus the map $\sigma_{\breve{J}}:\mathrm{O}(n)\rightarrow \mathrm{SkewProj}(n,2r)$ is surjective. 

The stabilizer of $\breve{J}$ under the group action $\sigma$, i.e., the set $\mathcal{O}_{\breve{J}}$ of matrices $O\in\mathrm{O}(n)$ such that $\sigma(O, \breve{J}) = \breve{J}$, is given by 
\begin{equation*}
	\mathcal{O}_{\breve{J}}  = \left\{\begin{bmatrix}
		M&0\\
		0&R
	\end{bmatrix}\ | \ M\in\mathrm{OSp}(2r),R\in\mathrm{O}(n-2r) \right\}\simeq \mathrm{OSp}(2r)\times \mathrm{O}(n-2r).
\end{equation*}
For any $Q\in \mathrm{O}(n)$, let $P = \sigma_{\breve{J}}(Q)$. The stabilizer of $P$ is $\mathcal{O}_P = Q\mathcal{O}_{\breve{J}}Q^\top \simeq \mathcal{O}_{\breve{J}}$. Therefore, by \cite[Thm.~4.4.3]{Guigui2023}, the mapping $\sigma$ induces a diffeomorphism such that
\begin{equation*}
	\mathrm{SkewProj}(n,2r) \simeq \mathrm{O}(n)/(\mathrm{OSp}(2r)\times \mathrm{O}(n-2r)).
\end{equation*}
By \cite[Thm.~4.4.2]{Guigui2023}, the mapping $\sigma_{\breve{J}}:\mathrm{O}(n)\to \mathrm{SkewProj}(n,2r)$ is a submersion. Now, we derive the metric that makes it a \emph{Riemannian submersion}.
The total space $\mathrm{O}(n)$ is a Riemannian manifold with the metric $\overline{g}$ such that, for all $\overline{\xi}_\mathrm{a} ,\overline{\xi}_\mathrm{b} \in T_Q \mathrm{O}(n)$, $\overline{\xi}_{\mathrm{a},\mathrm{b}} = Q\Omega_{\mathrm{a},\mathrm{b}}$, we have
\begin{equation*}
	\overline{g}_Q(\overline{\xi}_\mathrm{a},\overline{\xi}_\mathrm{b}) = \frac{1}{2}\mathrm{tr}(\Omega_\mathrm{a}^\top \Omega_\mathrm{b}).
\end{equation*}
The differential of $\sigma_{\breve{J}}$ at $Q\in\mathrm{O}(n)$ in a tangent direction $\overline{\xi}=Q\Omega\in T_Q \mathrm{O}(n)$ is given by
\begin{equation*}
	\mathrm{D}\sigma_{\breve{J}}(Q):T_Q \mathrm{O}(n) \to T_{\sigma_{\breve{J}}(Q)} \mathrm{SkewProj}(n,2r):Q\Omega\mapsto  Q(\Omega\breve{J} - \breve{J}\Omega)Q^\top.
\end{equation*}
 The set $\sigma_{\breve{J}}^{-1}(P)$ is the \emph{fiber} above $P$. The \emph{vertical space} at $Q\in \sigma_{\breve{J}}^{-1}(P)$ (the tangent space to the fiber) is the kernel of $\mathrm{D}\sigma_{\breve{J}}(Q)$~\cite[Def.~5.1.2]{Guigui2023}:
\begin{equation*}
	\ker(\mathrm{D}\sigma_{\breve{J}}(Q)) = \left\{Q\begin{bmatrix}\Omega_{11}&0\\0&\Omega_{22}\end{bmatrix}\ | \ \Omega_{11}\in\mathfrak{osp}(2r),\ \Omega_{22} \in\mathfrak{so}(n-2r)\right\} \eqcolon \mathcal{V}_Q.
\end{equation*}
The orthogonal complement to $\mathcal{V}_Q$ with respect to $\overline{g}$ (the horizontal space) is thus
\begin{equation*}
	\mathcal{H}_Q=\left\{Q\begin{bmatrix}A&-B^\top\\ B&0\end{bmatrix} \ | \ A\in\mathfrak{osp}(2r)^\perp,\ B\in\mathbb{R}^{(n-2r)\times 2r}\right\}.
\end{equation*}
Still consider $P = \sigma_{\breve{J}}(Q)$. Since $\sigma_{\breve{J}}$ is a submersion, $\mathrm{D}\sigma_{\breve{J}}(Q)|_{\mathcal{H}_Q}$ is bijective and thus, for every $\xi\in T_P \mathrm{SkewProj}(n,2r)$, there exists a unique horizontal lift $\overline{\xi}\in \mathcal{H}_Q$ such that $\mathrm{D}\sigma_{\breve{J}}(Q)[\overline{\xi}] = \xi$.
 If $\overline{\xi}= Q\begin{bmatrix}A&-B^\top\\ B&0\end{bmatrix}\in \mathcal{H}_Q$, this yields
\begin{equation*}
	\mathrm{D}\sigma_{\breve{J}}(Q)[\overline{\xi}]=\overline{\xi}\breve{J}Q^\top + Q\breve{J}\overline{\xi}^\top = Q\begin{bmatrix}2AJ&-(BJ)^\top\\ BJ&0\end{bmatrix}Q^\top\eqcolon \xi.
\end{equation*}
Thus, the tangent space at $P$ is given by
\begin{equation*}
	T_P\mathrm{SkewProj}(n,2r) = \left\{ Q\begin{bmatrix}2AJ&-(BJ)^\top\\ BJ&0\end{bmatrix}Q^\top \ | \ A \in \mathfrak{osp}(2r)^\perp, \ B\in\mathbb{R}^{(n-2r)\times 2r}\right\}.
\end{equation*}
By \cite[Prop.~5.1.2]{Guigui2023}, the unique Riemannian metric $g$ on $\mathrm{SkewProj}(n,2r)$ such that $\sigma_{\breve{J}}$ is a Riemannian submersion is given by
\begin{equation*}
	g_P(\xi_\mathrm{a},\xi_\mathrm{b}) = \overline{g}_Q(\overline{\xi}_\mathrm{a},\overline{\xi}_\mathrm{b}) = \frac12 \mathrm{tr}(A_\mathrm{a}^\top A_\mathrm{b}) + \mathrm{tr}(B_\mathrm{a}^\top B_\mathrm{b}).
\end{equation*}
For $\xi = Q\begin{bmatrix}2AJ&-(BJ)^\top\\ BJ&0\end{bmatrix}Q^\top\in T_P\mathrm{SkewProj}(n,2r)$, the Riemannian exponential is given by
\begin{equation*}
	\mathrm{Exp}_P(\xi) = \sigma_{\breve{J}}\left(\mathrm{Exp}_Q(\overline{\xi})\right) = Q\exp\left(\begin{bmatrix}
	A&-B^\top\\
	B&0
	\end{bmatrix}\right)\breve{J} \exp\left(\begin{bmatrix}
	A&-B^\top\\
	B&0
	\end{bmatrix}\right)^\top Q^\top .
\end{equation*}

For $\mathrm{St}(n,2r)$ equipped with the canonical metric ($\beta=\frac12$), if $P = Q\breve{J}Q^\top$ and $V = QI_{n\times2r}$, then 
\begin{equation*}
	T_P\mathrm{SkewProj}(n,2r) \simeq \mathcal{H}_Q \simeq \mathcal{H}_V \simeq T_{\pi(V)}\mathrm{St/OSp}(n,2r).
\end{equation*}  
The Riemannian manifolds $\mathrm{St/OSp}(n,2r)$ and $\mathrm{SkewProj}(n,2r)$ are isometric. 
\section{Riemannian optimization with $\mathrm{St/OSp}(n,2r)$}\label{sec:riemannian_optimization}
\begin{figure}[h]
	\centering
	\includegraphics[width = 0.3\textwidth]{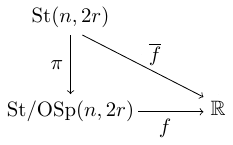}
	\caption{Commutative diagram of the optimization problem on the quotient manifold $\mathrm{St/OSp}(n,2r)$ and its lift to the total space $\mathrm{St}(n,2r)$.}
	\label{fig:relation}
\end{figure}

We have obtained the necessary tools to compute the dominant invariant subspace of a skew-symmetric matrix $\Omega\in\mathrm{Skew}(n)$. We consider the function $f$ defined by
\begin{align*}
	f:\mathrm{St/OSp}(n,2r)\rightarrow \mathbb{R}:[V]_\mathrm{eq}\mapsto \overline{f}(V) = -\frac12\mathrm{tr}(V^\top \Omega V J).
\end{align*}
The function $\overline{f}:\mathrm{St}(n,2r)\rightarrow \mathbb{R}$ is the lift of $f$ to the total space $ \mathrm{St}(n,2r)$, and $\dbar{f}:\mathbb{R}^{n\times 2r}\rightarrow \mathbb{R}:V\mapsto -\frac12\mathrm{tr}(V^\top \Omega V J)$ is the extension of $\overline{f}$ to the ambient space. The function $f$ is well-defined on $\mathrm{St/OSp}(n,2r)$ because its lift $\overline{f}$ is invariant under the action of $\mathrm{OSp}(2r)$. The function $f$ is smooth because $\overline{f}$ is smooth on the total space~\cite[Prop.~3.4.5]{absil2008optimization}. This relation is represented in the commutative diagram of \cref{fig:relation}.
\subsection{First-order optimization}\label{sec:first_order_optimization}
We start by computing the Riemannian gradient of $f$ at $\pi(V)$, denoted by $\mathrm{grad}f(\pi(V))$. More precisely, we compute its lift to the horizontal space $\mathcal{H}_V$ denoted by $\overline{\mathrm{grad}f}(V)$.
\begin{lemma}
	Let $V\in\mathrm{St}(n,2r)$ and $\Omega_\parallel \coloneq V^\top\Omega V$. The lift to $\mathcal{H}_V$ of the Riemannian gradient of $f$ at $\pi(V)$ is given by
	\begin{equation}\label{eq:grad}
		\overline{\mathrm{grad} f}(V) = -\Omega V J   + V\mathrm{sym}(\Omega_\parallel J).
	\end{equation}
\end{lemma}
\begin{proof}
The directional derivative of $\dbar{f}$ in a direction $Z\in \mathbb{R}^{n\times 2r}$ is given by
\begin{align*}
	\mathrm{D}\dbar{f}(V)[Z] = -\frac12\left( \mathrm{tr}(Z^\top \Omega V J  + V^\top \Omega Z J)\right)= \mathrm{tr}(Z^\top (-\Omega V J  )).
	\end{align*}
By definition of the Euclidean gradient, we have
\begin{equation*}
	\mathrm{D}\dbar{f}(V)[Z] = \langle Z,\nabla \dbar{f}(V)\rangle_\mathrm{F}\eqcolon\mathrm{tr}(Z^\top \nabla\dbar{f}(V))\Longrightarrow \nabla\dbar{f}(V) = -\Omega V J .
\end{equation*}
 Since $\overline{f}$ is constant on every equivalence class $[V]_\mathrm{eq}$, we have the fundamental property that $\overline{\mathrm{grad}f}(V) = \mathrm{grad}\overline{f}(V)$~\cite[Eq.~3.39]{absil2008optimization}. Let $\Omega_\parallel \coloneq V^\top\Omega V$, by \cite[Eq.~3.37]{absil2008optimization}, it follows that
\begin{align*}
	\overline{\mathrm{grad} f}(V) &=  \mathrm{Proj}_{T_V\mathrm{St}(n,2r)}(\nabla\dbar{f}(V))\\*
	&= \nabla\dbar{f}(V) - V \mathrm{sym}(V^\top\nabla\dbar{f}(V))\\
	&= -\Omega V J   + V\mathrm{sym}(\Omega_\parallel J).
\end{align*}
\end{proof}

Stationary points of $f$ are characterized by $\overline{\mathrm{grad}f}(V^\star) = 0$. In particular, multiplying the equation by $\Pi^\star \coloneq I_n - V^\star V^{\star\top}$ yields $\Pi^\star\Omega V^\star J  = 0$. Thus $\Omega V^\star = V^\star\Omega_\parallel^\star $, so $V^\star$ spans an invariant subspace of $\Omega$. Moreover, multiplying the equation by $V^{\star\top}$ yields $\Omega_\parallel^\star J = J\Omega_\parallel^\star$, i.e., $\Omega_\parallel^\star$ is skew-symmetric Hamiltonian. It remains to show that if $f$ is maximized, then $V^\star$ spans the unique dominant invariant subspace of $\Omega$ (under \cref{ass:non_degenerate}). This is done in \cref{sec:second_order_optimization}. In fact, we show that the lifted minimizers of $f$ also span the dominant invariant subspace, hence $f$ could be minimized as well.

The formula \eqref{eq:grad} directly translates to the implementation of first-order optimization algorithms such as Riemannian gradient descent, see, e.g.,~\cite[Chap.~4]{absil2008optimization} or nonlinear conjugate gradient methods~\cite{Smith1994optimization,Edelman98geometry,absil2008optimization}. We give the pseudo-code for the nonlinear conjugate gradients method in \cref{alg:nonlinear_cg}. The Riemannian optimization algorithms on $\mathrm{St/OSp}(n,2r)$ should be implemented in the total space $\mathrm{St}(n,2r)$ with a retraction $\overline{\mathrm{retr}}$ satisfying the compatibility condition \eqref{eq:compatible_retr}, e.g., the polar-based retraction.

\begin{algorithm}
	\caption{Nonlinear Conjugate Gradients for $\max f$~\cite[Alg.~13]{absil2008optimization}}\label{alg:conjugate_gradient}
	\begin{algorithmic}
		\State \textbf{Input:} $\Omega\in\mathrm{Skew}(n)$, $V_0\in\mathrm{St}(n,2r)$, $\varepsilon>0$, $ G_{-1}=0$, $\overline{\xi}_{-1}=0$ and $k=0$.
		\While{$\|G_k\|_\mathrm{F} >	 \varepsilon$}	
			\State Compute $G_k =  \overline{\mathrm{grad}f}(V_k)$.
			\State Set $\beta_k =\langle G_k, G_k - \mathrm{Proj}_{\mathcal{H}_{V_k}}(G_{k-1})\rangle_\mathrm{F}/\langle G_k,G_k\rangle_\mathrm{F}$. \Comment{Polak-Ribière}
			\State Update $\overline{\xi}_k = G_k + \max(\beta_k, 0)\mathrm{Proj}_{\mathcal{H}_{V_k}}(\overline{\xi}_{k-1})$.
			\State Update $V_{k+1} = \overline{\mathrm{retr}}_{V_{k}}(\alpha_k \overline{\xi}_{k})$ for a chosen step size $\alpha_k>0$.
			\State Set $k \gets k+1$.
		\EndWhile\\
		\Return  $V_k$
	\end{algorithmic}
	\label{alg:nonlinear_cg}
\end{algorithm}

\subsection{Second-order optimization}\label{sec:second_order_optimization}
Second-order optimization algorithms such as Riemannian Newton trust-region (RTR)~\cite{Absil2007rtr,absil2008optimization,Boumal2023Introduction} or Riemannian Newton methods~\cite{Smith1994optimization,Edelman98geometry,absil2004grassmann_newton} require the Riemannian Hessian of $f$ on $\mathrm{St/OSp}(n,2r)$, or for computational purposes, its lift. Similarly to the notation we used for the Riemannian gradient, we denote the lift of $\mathrm{Hess}f(\pi(V))$ by $\overline{\mathrm{Hess}f}(V)$.

\begin{lemma}
	Let $V\in\mathrm{St}(n,2r)$ and $\Omega_\parallel \coloneq V^\top\Omega V$. The lift of the Riemannian Hessian of $f$ at $\pi(V)$ is given by
	\begin{equation}\label{eq:hess}
		\overline{\mathrm{Hess}f}(V)[\overline{\eta}] = \mathrm{Proj}_{\mathcal{H}_V}(-\Omega\overline{\eta} J + \overline{\eta}\mathrm{sym}(\Omega_\parallel J)), \quad \text{for all } \overline{\eta} \in \mathcal{H}_V.
	\end{equation}
\end{lemma}
\begin{proof}
	By \cite[Prop.~5.3.3]{absil2008optimization}, the (lifted) Riemannian Hessian is given by $$\overline{\mathrm{Hess}f}(V)[\overline{\eta}] = \mathrm{Proj}_{\mathcal{H}_V}(\mathrm{D}\overline{\mathrm{grad}f}(V)[\overline{\eta}]).$$
For every $\overline{\eta}\in \mathcal{H}_V$, we have
\begin{align}
	\nonumber
	\mathrm{D}\overline{\mathrm{grad}f}(V)[\overline{\eta}]&=-\Omega\overline{\eta} J + \overline{\eta}\mathrm{sym}(\Omega_\parallel J) + \frac{V}{2} \left((\overline{\eta}^\top\Omega V + V^\top \Omega\overline{\eta})J + J (\overline{\eta}^\top \Omega V + V^\top \Omega\overline{\eta})\right)\\
	\nonumber
	&= -\Omega\overline{\eta} J + \overline{\eta}\mathrm{sym}(\Omega_\parallel J) + 2V\mathrm{sym}\left(\mathrm{skew}(\overline{\eta}^\top\Omega V) J\right).
\end{align}
The last term vanishes with the projection onto the horizontal space $\mathcal{H}_V$, and thus, $\overline{\mathrm{Hess}f}(V)[\overline{\eta}] = \mathrm{Proj}_{\mathcal{H}_V}(-\Omega\overline{\eta} J + \overline{\eta}\mathrm{sym}(\Omega_\parallel J))$.
\end{proof}

The formula \eqref{eq:hess} is suitable for the implementation of a Riemannian trust-region method using truncated conjugate gradients (RTR-tCG), see~\cite{Absil2007rtr}. Later, in \cref{sec:experiments_second_order}, we show the efficiency of RTR-tCG for computing global optima of the objective function $f$ with local superlinear convergence.

\subsubsection{Definiteness of the Riemannian Hessian}
We have shown in \cref{sec:first_order_optimization} that $\Omega_\parallel^\star$ is skew-symmetric Hamiltonian at stationary points. In order to analyze the definiteness of the Riemannian Hessian at stationary points, we need to consider a canonical decomposition of skew-symmetric Hamiltonian matrices. 
\begin{lemma}\label{lem:ssh_decomposition}
	Let $\breve{\Omega}\in\mathfrak{osp}(2r)$, then there exists $M\in\mathrm{OSp}(2r)$ and a diagonal matrix $D\in\mathbb{R}^{r\times r}$ such that $\breve{\Omega} = M(J_2\otimes D) M^\top$.
\end{lemma}
\begin{proof}
	Since $\breve{\Omega}\in\mathfrak{osp}(2r)$, we have $\breve{\Omega}  = \left[\begin{smallmatrix}
		\breve{\Omega}_\mathrm{a} & -H\\
		H& \breve{\Omega}_\mathrm{a}
	\end{smallmatrix}\right]$ where $\breve{\Omega}_\mathrm{a} =-\breve{\Omega}_\mathrm{a}^\top$ and $H = H^\top$. Therefore, the matrix $H+\mathrm{i}\breve{\Omega}_\mathrm{a}$ is Hermitian and there exists a unitary matrix $U\in\mathrm{U}(r)$ and a real diagonal matrix $D\in\mathbb{R}^{r\times r}$ such that $H+\mathrm{i}\breve{\Omega}_\mathrm{a} = UD U^\ast$. Let $M = \left[\begin{smallmatrix}
		\Im(U) & -\Re(U)\\
		\Re(U) & \Im(U)
	\end{smallmatrix}\right]\in\mathrm{OSp}(2r)$, then the Hermitian eigenvalue decomposition is equivalent to $\breve{\Omega} = M (J_2\otimes D) M^\top$.
\end{proof}
The decomposition of \cref{lem:ssh_decomposition} is close to an RSD in the sense of \cref{lem:rsd_skew_symmetric}, but the diagonal elements of $D$ are not restricted to be non-negative, and this matters in the characterization of the definiteness of the Riemannian Hessian at stationary points.
\begin{theorem}\label{thm:negative_definite_hessian}
	Let $n\geq 2r$ and assume \cref{ass:non_degenerate} holds. Let $V^\star\in\mathrm{St}(n,2r)$ such that $\overline{\mathrm{grad}f}(V^\star) = 0$, $\Omega_\parallel^\star\coloneq V^{\star\top}\Omega V^\star\in \mathfrak{osp}(2r)$ and $\Omega_\parallel^\star = M (J_2\otimes D) M^\top$ where $M\in\mathrm{OSp}(2r)$ and $D$ is a diagonal matrix. 
	If $V^\star$ spans the dominant invariant subspace of $\Omega$, then 
	\begin{equation*}
		\text{the Riemannian Hessian $\overline{\mathrm{Hess}f}(V^\star)|_{\mathcal{H}_{V^\star}}$ is }\begin{cases}
			\text{negative definite if }  D\succ 0,\\
			\text{positive definite if } D\prec 0,\\
			\text{indefinite otherwise.} 
		\end{cases}
	\end{equation*}  
	If $V^\star$ does not span the dominant invariant subspace of $\Omega$, the Riemannian Hessian is indefinite.
\end{theorem}
\begin{proof}
Since $\overline{\mathrm{grad}f}(V^\star) = 0$, it holds that $\Pi^\star \Omega V^\star = 0$. Thus, letting $\overline{\eta} = V^\star A + Y\in\mathcal{H}_{V^\star}$ and $\Omega_\perp^\star\coloneq \Pi^\star \Omega \Pi^\star$, the Riemannian Hessian simplifies to
\begin{align*}
	\overline{\mathrm{Hess}f}(V^\star)[\overline{\eta}] &= \mathrm{Proj}_{\mathcal{H}_{V^\star}}(-\Omega\overline{\eta} J + \overline{\eta}\Omega_\parallel J)\\
	&= -\Omega_\perp^\star Y J + Y\Omega_\parallel^\star J + V^\star(\Omega_\parallel^\star J A + A \Omega_\parallel^\star J).
\end{align*}
Consequently, using $AJ = -JA$ and $\Omega_\parallel^\star J = J\Omega_\parallel^\star$, we have
\begin{align*}
	\langle \overline{\eta}, \overline{\mathrm{Hess}f}(V^\star)[\overline{\eta}]\rangle_\mathrm{F} &= \mathrm{tr}(-Y^\top \Omega_\perp^\star Y J+Y^\top Y \Omega_\parallel^\star J) +\mathrm{tr}(-A^\top \Omega_\parallel^\star A J+A^\top A \Omega_\parallel^\star J)\\
	&= \mathrm{tr}(-Y^\top \Omega_\perp^\star Y J + Y^\top Y \Omega_\parallel^\star J) +2 \mathrm{tr}(A^\top A \Omega_\parallel^\star J).
\end{align*}
Since  $\Omega_\parallel^\star = M (J_2\otimes D) M^\top$ where  $MJ = JM$, it follows that
\begin{equation*}
	\mathrm{tr}(A^\top A \Omega_\parallel^\star J) = \mathrm{tr}(M^\top A^\top A M (J_2\otimes D) J) = \mathrm{tr}\left((M^\top A^\top A M) (-I_2\otimes D)\right) \eqcolon t_A.
\end{equation*}
Assume $A\neq 0$. If $D\succ 0$, then $t_A < 0$. If $D\prec 0$, then $t_A > 0$. If $D$ has both positive and negative diagonal entries, we can always choose $A$ such that $t_A$ is either positive or negative.

Consider an RSD $\Omega_\perp^\star = Q_\perp(J_2\otimes \Sigma_\perp)Q_\perp^\top$ from \cref{lem:rsd_skew_symmetric}. Letting $\widetilde{Y} = Q_\perp  Y M$, we have
\begin{align*}
	\mathrm{tr}(-Y^\top \Omega_\perp^\star Y J + Y^\top Y \Omega_\parallel^\star J)  = \mathrm{tr}\left(-\widetilde{Y}^\top (J_2\otimes \Sigma_\perp) \widetilde{Y} J - \widetilde{Y}^\top \widetilde{Y}(I_2\otimes D)\right)\eqcolon t_Y.
\end{align*}
Assume $Y\neq 0$. If $D\succ 0$, then $t_Y < 0$ because all singular values of $\Sigma_\perp$ are smaller than the smallest singular value of $D$. Conversely, if $D\prec 0$, then $t_Y > 0$ for the same reason. If $D$ has both positive and negative diagonal entries, one can simply set $Y=0$ to obtain $t_Y = 0$ and choose $A$ such that $t_A$ is either positive or negative.

Thus, if $\overline{\eta}\neq 0$, we have shown that the Riemannian Hessian is (i) negative definite if $D\succ 0$, (ii) positive definite if $D\prec 0$, and (iii) indefinite otherwise. This result holds only for stationary points $V^\star$ that span the dominant invariant subspace of $\Omega$.

Now assume $V^\star$ spans an invariant subspace of $\Omega$ that is not dominant, i.e.,  $|D|$ contains at least one singular value $\underline{\sigma}$ that is strictly smaller than the largest singular value of $\Sigma_\perp$. Let $\overline{\sigma}$ be the largest singular value of $\Sigma_\perp$. Assume w.l.o.g.~that the $r$th diagonal entry of $D$ is equal to $\underline{c}\underline{\sigma}$, $\underline{c}\in\{\pm1\}$. Then, choose $\widetilde{Y}$ such that $\widetilde{Y}^\top \widetilde{Y}=I_2 \otimes (0_{r-1} \oplus 1)$ and  $\widetilde{Y}^\top(J_2\otimes \Sigma_\perp)\widetilde{Y} = J_2\otimes ( 0_{r-1} \oplus\pm \overline{c}\overline{\sigma})$, $\overline{c}\in\{\pm1\}$. $\underline{c}$ is imposed by $V^\star$ but $\overline{c}$ is free. Then, by construction,
\begin{equation}\label{eq:indefiniteness}
	\mathrm{tr}\left(-\widetilde{Y}^\top (J_2\otimes \Sigma_\perp) \widetilde{Y} J - \widetilde{Y}^\top \widetilde{Y}(I_2\otimes D)\right) = 2(\overline{c}\overline{\sigma} - \underline{c}\underline{\sigma}).
\end{equation}
If $\overline{c} = \underline{c}$, then \eqref{eq:indefiniteness} has the sign of $\underline{c}$. If $\overline{c} = - \underline{c}$, then \eqref{eq:indefiniteness} has the sign of $-\underline{c}$. Thus, by choosing $A=0$, \eqref{eq:indefiniteness} can be made either positive or negative, and the Riemannian Hessian is indefinite.
\end{proof}
\begin{remark}
	Assume \cref{ass:non_degenerate} holds. Then, it follows from \cref{thm:negative_definite_hessian} that the maximizer of $f$ is unique because all maximizers of $\overline{f}$ belong to the same equivalence class.
\end{remark}

Using classical results about the convergence of RTR-tCG, \cref{thm:negative_definite_hessian} allows us to conclude that when the iterates of RTR-tCG applied to $-f$ (in order to have a minimization problem) converge to a minimizer $\pi(V^\star)$, they do so with a superlinear local rate of convergence.

\begin{corollary}
	Let $n\geq 2r$ and assume \cref{ass:non_degenerate} holds. Consider RTR-tCG~\cite[Alg.~6.3]{Boumal2023Introduction} applied to $-f$ with $H_k = -\mathrm{Hess}f(\pi(V_k))$ and $\mathrm{retr}_{\pi(V_k)}(\xi)= \pi \circ \overline{\mathrm{retr}}_{V_k}(\overline{\xi})$ where $\overline{\mathrm{retr}}$ is the polar-based retraction. Then, all accumulation points of the iterates of RTR-tCG are critical points of $-f$. If the unique minimizer $\pi(V^\star)$ of $-f$ belongs to these critical points, then the iterates converge to it with a local superlinear rate.
	
\end{corollary}
\begin{proof}
	We have to show that the assumptions of \cite[Cor.~6.33]{Boumal2023Introduction} hold.
    The manifold $\mathrm{St/OSp}(n,2r)$ is compact and the objective function $-f$ is smooth. As a consequence, the sublevel sets of $-f$ are compact. Moreover, since the polar-based retraction is second-order accurate~\cite[p.~242]{Boumal2023Introduction}, it holds that $\mathrm{Hess}(f\circ\mathrm{retr}_{\pi(V_k)})(0) = \mathrm{Hess}f(\pi(V_k))$~\cite[Prop.~5.5.5]{absil2008optimization}. The claim follows by \cite[Cor.~6.33]{Boumal2023Introduction}.
\end{proof}

\subsubsection{Riemannian Newton method on $\mathrm{St/OSp}(n,2r)$ in $\mathbb{R}^{n\times 2r}$}
As an aside, we briefly consider solving the Riemannian Newton equation:
\begin{equation*}
	\overline{\mathrm{Hess}f}(V)[\overline{\eta}] = -\overline{\mathrm{grad}f}(V),\quad \overline{\eta}\in \mathcal{H}_V.
\end{equation*}
This equation can be written as a system of matrix equations by considering the decomposition $\overline{\eta} = V A + Y$ with $A\in \mathfrak{osp}(2r)^\perp$ and $V^\top Y = 0$. We give the details of the derivation in~\cref{sec:newton_f}.
Letting $M_\mathrm{a} \coloneq \Omega_\parallel - J\Omega_\parallel J$,  $M_\mathrm{b} \coloneq \Omega_\parallel + J\Omega_\parallel J$, and $N(Y)\coloneq \mathrm{skew}(V^\top \Omega Y)$, the system of equations for $A$ and $Y$ is
\begin{equation*}
	\begin{cases}
	M_\mathrm{a}A -A M_\mathrm{a} = -M_\mathrm{b} - N(Y) - JN(Y)J,\\
	
		\Omega_\perp Y - Y M_\mathrm{a} = -\Pi \Omega V (I+A).
	\end{cases}
\end{equation*}
At a stationary point $V^\star$, we have $N(Y) = 0$ because $V^{\star\top}\Omega Y=0$. Using the approximation $N(Y)=0$, the first matrix equation becomes independent of $Y$ and can be solved first, in the least-squares sense. The second matrix equation is then solved for $Y$ in a matrix-free manner using iterative methods such as conjugate gradients~\cite{Greif09skewcg}. At iteration $k$, the Riemannian Newton update is given by $V_{k+1} = \overline{\mathrm{retr}}_{V_k}(V_k A_k + Y_k)$.

However, the Riemannian Newton method is not suitable when the number of possible invariant subspaces of dimension $2r$ is as large as the binomial coefficient $\binom{\lfloor n/2\rfloor}{r}$. Therefore, we do not investigate further its convergence properties.
\section{Riemannian optimization on $\mathrm{Gr}(n,2r)$ via the nuclear norm}\label{sec:nuclear_norm}
We consider an alternative approach for computing the dominant invariant subspace of $\Omega$, defined on the well-known Grassmann manifold $\mathrm{Gr}(n,2r)$. For a symmetric positive definite matrix $H$, we have $\mathrm{tr}(V^\top H V) = \|V^\top H V\|_*$ where $$\|\cdot\|_*:\mathbb{R}^{n\times p}\to \mathbb{R}:X\mapsto\sum_{i=1}^{\min(n,p)} \sigma_i(X),$$ is the nuclear norm. The objective function remains non-trivial with a skew-symmetric matrix $\Omega$. 
Therefore, consider the optimization problem
\begin{align*}
	\max_{[V]_\mathrm{eq}^\mathrm{Gr}\in\mathrm{Gr}(n,2r)} h([V]_\mathrm{eq}^\mathrm{Gr}),\quad \text{where} \quad h:\mathrm{Gr}(n,2r)\rightarrow \mathbb{R}:[V]_\mathrm{eq}^\mathrm{Gr}\mapsto \frac12\|V^\top \Omega V\|_*.
\end{align*}
The nuclear norm is unitarily invariant, hence the function $h$ is well-defined on $\mathrm{Gr}(n,2r)$. We define $\overline{h}:\mathrm{St}(n,2r)\rightarrow \mathbb{R}$, the lift to the total space, and $\dbar{h}:\mathbb{R}^{n\times 2r}\rightarrow \mathbb{R}$, the extension to the ambient space. As shown later in \cref{thm:negative_definite_hessian_g}, the function $\overline{h}$ attains its maximum if $V^\star$ spans a dominant invariant subspace of $\Omega$.

An advantage of working with $h$ instead of $f$ is that the Grassmann manifold is known. A drawback is that $h$ is not differentiable when $V^\top \Omega V$ is singular. Indeed, by \cite[Thm.~3.1]{lewis1995convex}, the function $\dbar{h}$ is differentiable if and only if $V^\top \Omega V$ is non-singular. \cref{ass:non_degenerate} does not prevent $V^\top \Omega V$ from being singular, see, e.g., 
\begin{equation}\label{eq:non_differentiable_example}
	\Omega = \begin{bmatrix}
		0 & 0 & -2 & 0\\
		0 & 0 & 0 & -1\\
		2 & 0 & 0 & 0\\
		0 & 1 & 0 & 0
	\end{bmatrix},\quad\text{and}\ V = \begin{bmatrix}
		0&0\\
		1&0\\
		0&1\\
		0&0
	\end{bmatrix}\Longrightarrow V^\top \Omega V = 0.
\end{equation}
However, if \cref{ass:non_degenerate} holds and $V^\star$ spans the dominant invariant subspace of $\Omega$, then $V^\top \Omega V$ has full rank in a neighborhood of $V^\star$ since non-singular matrices form an open set. By~\cite[Prop.~3.4.5]{absil2008optimization}, $h$ is differentiable in a neighborhood of $[V^\star]_\mathrm{eq}^\mathrm{Gr}$. 

\begin{remark}
	Non-differentiable points of $h$ are not a concern if $h$ is maximized since the maximum is located at a differentiable point under \cref{ass:non_degenerate}. However, it can be expected that the minimum of $h$ is attained at non-differentiable points in view of \eqref{eq:non_differentiable_example}, making the minimization problem more challenging.
\end{remark}

In \cref{lem:grad_g}, we provide a closed-form expression of the Riemannian gradient of $h$, lifted to the tangent space $\mathcal{H}_V^\mathrm{Gr}$.
\begin{lemma}\label{lem:grad_g}
	Let $V\in\mathrm{St}(n,2r)$ and assume that $\Omega_\parallel(V) \coloneq V^\top \Omega V$ is non-singular. Let $\Theta(V)$ denote the orthogonal polar factor of $\Omega_\parallel(V)$. Then, the lift of the Riemannian gradient of $h$ to $\mathcal{H}_V^\mathrm{Gr}$ is given by
	\begin{equation*}
		\overline{\mathrm{grad}h}(V) = -(\Omega V - V\Omega_\parallel(V))\Theta(V).
	\end{equation*}
\end{lemma}
\begin{proof}
Since $\Omega_\parallel(V)$ is nonsingular, $\Theta(V) \coloneq\Omega_\parallel(V)\left(-\Omega_\parallel(V)^2\right)^{-1/2} $ is the unique orthogonal polar factor of $\Omega_\parallel(V)$~\cite{Higham1986polar}. Moreover, $\Theta(V) = -\Theta(V)^\top$. Let us introduce the notation $q(A)\coloneq \frac12 \|A\|_*$ such that $\dbar{h}(V) =q(\Omega_\parallel(V)) $. By~\cite[Thm.~3.1]{lewis1995convex}, the Euclidean gradient of $q$ with respect to $\Omega_\parallel(V)$ is $\nabla_{\Omega_\parallel(V)}q(\Omega_\parallel(V)) = \frac12 \Theta(V)$. By the chain rule, we have
\begin{align*}
	\mathrm{D}\dbar{h}(V)[Z] &= \mathrm{D}q(\Omega_\parallel(V))[\mathrm{D}\Omega_\parallel(V)[Z]]\\
	&= \langle \nabla_{\Omega_\parallel(V)}q(\Omega_\parallel(V)), \mathrm{D}\Omega_\parallel(V)[Z]\rangle_\mathrm{F} \\
	&= \frac12\langle\Theta(V),Z^\top\Omega V + V^\top\Omega Z\rangle_\mathrm{F} \\
	&= \langle Z, -\Omega V\Theta(V)\rangle_\mathrm{F}.
\end{align*}
The Euclidean gradient of $\dbar{h}$ is thus given by
$\nabla \dbar{h}(V) = -\Omega V\Theta(V)$. By \cite[Eq.~3.37]{absil2008optimization}, we obtain the lifted Riemannian gradient
\begin{align*}
	\overline{\mathrm{grad}h}(V)&=\mathrm{Proj}_{\mathcal{H}_V^\mathrm{Gr}}(\nabla \dbar{h}(V))\\
	&= -(\Omega V - V\Omega_\parallel(V))\Theta(V).
\end{align*}
\end{proof}

If $\Omega_\parallel(V^\star)$ is non-singular, then $\overline{\mathrm{grad}h}(V^\star) = 0$ if and only if $\Omega V^\star = V^\star \Omega_\parallel(V^\star)$, 
i.e., $V^\star$ spans an invariant subspace of $\Omega$. Note that this approach requires the computation of the orthogonal polar factor $\Theta(V)$ at each iteration. 

By \cite[Prop.~5.3.4]{absil2008optimization}, we have $\overline{\mathrm{Hess}h}(V)[\overline{\eta}] =\Pi \mathrm{D}\overline{\mathrm{grad}h}(V)[\overline{\eta}]$ where the chain rule yields
\begin{equation*}
	 \mathrm{D}\overline{\mathrm{grad}h}(V)[\overline{\eta}] = 2\mathrm{sym}(\overline{\eta}  V^\top)\Omega V\Theta(V)-\Pi \Omega\overline{\eta}\Theta(V) - \Pi \Omega V\big(\mathrm{D}\Theta(V)[\mathrm{D}\Omega_\parallel(V)[\overline{\eta}]]\big).
\end{equation*}
As shown in \cref{lem:polar_variation}, computing the factor $\mathrm{D}\Theta(V)[\mathrm{D}\Omega_\parallel(V)[\overline{\eta}]]$ involves solving a Lyapunov equation. However, at a stationary point, we have $\Pi^\star\Omega V^\star=0$. Hence, around a stationary point $V^\star$, we have
\begin{align*}
	 \mathrm{D}\overline{\mathrm{grad}h}(V)[\overline{\eta}] =  2\mathrm{sym}(\overline{\eta} V^{\top})\Omega V\Theta(V)-\Pi \Omega\overline{\eta}\Theta(V) + \text{H.O.T.},
\end{align*}
where $\text{H.O.T.}$ denotes the higher-order term. This yields 
\begin{equation}\label{eq:hessian_g}
	\overline{\mathrm{Hess}h}(V)[\overline{\eta}] = - [\Pi \Omega\overline{\eta} - \Pi\overline{\eta} \Omega_\parallel(V)]\Theta(V)+ \text{H.O.T.}
\end{equation}
By dropping the higher-order term in \eqref{eq:hessian_g}, we obtain a tractable approximation of the Riemannian Hessian that is exact at stationary points. This formula is suitable for Riemannian trust-region methods. We show next that $h$ is maximized at a stationary point $V^\star$ that spans the dominant invariant subspace of $\Omega$.

\begin{theorem}\label{thm:negative_definite_hessian_g}
	Let $n\geq 2r$ and assume \cref{ass:non_degenerate} holds. Let $V^\star\in\mathrm{St}(n,2r)$ such that $\overline{\mathrm{grad}h}(V^\star) = 0$. Then, the Riemannian Hessian $\overline{\mathrm{Hess}h}(V^\star)|_{\mathcal{H}_{V^\star}^\mathrm{Gr}}$ is negative definite  if and only if $V^\star$ spans the dominant invariant subspace of $\Omega$.
\end{theorem}
\begin{proof}
	Define $\Omega_\parallel^\star \coloneq V^{\star\top}\Omega V^\star$ and $\Omega_\perp^\star \coloneq \Pi^\star\Omega\Pi^\star$. Consider the two RSD $\Omega_\parallel^\star =  Q_\parallel (J_2\otimes \Sigma_\parallel)Q_\parallel^\top$ and $\Omega_\perp^\star = Q_\perp(J_2 \otimes \Sigma_\perp)Q_\perp^\top$. In particular, it follows that $\Theta(V^\star) = Q_\parallel (J_2 \otimes I_r) Q_\parallel^\top = Q_\parallel JQ_\parallel^\top $. For all $\overline{\eta}\in \mathcal{H}_{V^\star}^\mathrm{Gr}$, define $\overline{\zeta} \coloneq Q_\perp^\top \overline{\eta} Q_\parallel$. Then, by \eqref{eq:hessian_g}, we have
	\begin{align*}
		\langle \overline{\eta}, \overline{\mathrm{Hess}h}(V^\star)[\overline{\eta}]\rangle_\mathrm{F} &= \mathrm{tr}(( -\overline{\eta}^\top \Omega_\perp^\star \overline{\eta}+\overline{\eta}^\top \overline{\eta} \Omega_\parallel^\star ) \Theta(V^\star))\\
		&= \mathrm{tr}(-\overline{\zeta}^\top (J_2 \otimes \Sigma_\perp)\overline{\zeta}J-\overline{\zeta}^\top \overline{\zeta}(I_2\otimes \Sigma_\parallel)).
	\end{align*}
	It follows that $\overline{\mathrm{Hess}h}(V^\star)|_{\mathcal{H}_{V^\star}^\mathrm{Gr}}$ is negative definite if and only if all singular values of $\Sigma_\perp$ are smaller than the smallest singular value of $\Sigma_\parallel$. This is satisfied if and only if $V^\star$ spans a dominant invariant subspace of $\Omega$ and thus $\Sigma_\parallel$ contains the dominant singular values.
\end{proof}

In \cref{cor:convergence_g}, we denote the canonical projection onto the Grassmann manifold by $\pi^\mathrm{Gr}:\mathrm{St}(n,2r)\to \mathrm{Gr}(n,2r): V\mapsto [V]_{\mathrm{eq}}^\mathrm{Gr}$. 
We can now conclude the classical convergence properties of RTR-tCG applied to $-h$ on $\mathrm{Gr}(n,2r)$, using the results of~\cite{Boumal2023Introduction}.
\begin{corollary}\label{cor:convergence_g}
	Let $n\geq 2r$ and assume \cref{ass:non_degenerate} holds. Moreover, assume $V_0\in \mathrm{St}(n,2r)$ is such that $h$ is smooth on $\pi^\mathrm{Gr}(\mathcal{D})$, where
	$$\mathcal{D} = \{V\in \mathrm{St}(n,2r): -\overline{h}(V)\leq -\overline{h}(V_0)\}.$$ Apply RTR-tCG~\cite[Alg.~6.3]{Boumal2023Introduction} to $-h$ with $H_k = -\mathrm{Hess}h(\pi^\mathrm{Gr}(V_k))$ and $\mathrm{retr}_{\pi^\mathrm{Gr}(V_k)}(\xi)= \pi^\mathrm{Gr} \circ \overline{\mathrm{retr}}_{V_k}(\overline{\xi})$ where $\overline{\mathrm{retr}}$ is the polar-based retraction. Then, all accumulation points of the iterates of RTR-tCG are critical points of $-h$. If the unique minimizer $\pi^\mathrm{Gr}(V^\star)$ of $-h$ belongs to these critical points, then the iterates converge to it with a local superlinear rate.
\end{corollary}
\begin{proof}
	The assumptions of \cite[Cor.~6.33]{Boumal2023Introduction} hold. Indeed, the manifold $\mathrm{Gr}(n,2r)$ is compact and the objective function $-h$ is smooth on $\pi^\mathrm{Gr}(\mathcal{D})$. As a consequence, the sublevel sets of $-h$ are compact. Moreover, since the polar-based retraction is second-order accurate~\cite[p.~242]{Boumal2023Introduction}, it holds that $\mathrm{Hess}(h\circ\mathrm{retr}_{\pi^\mathrm{Gr}(V_k)})(0) = \mathrm{Hess}h(\pi^\mathrm{Gr}(V_k))$~\cite[Prop.~5.5.5]{absil2008optimization}. The claim follows by \cite[Cor.~6.33]{Boumal2023Introduction}.
\end{proof}

Finally, we can briefly discuss a Riemannian Newton method for $h$. The Newton equation is given by $\overline{\mathrm{Hess}h}(V)[\overline{\eta}] = -\overline{\mathrm{grad}h}(V)$ for $\overline{\eta}\in \mathcal{H}_{V}^\mathrm{Gr}$. Thus, by using $\Pi\overline{\eta}=\overline{\eta}$, $\Omega_\perp\coloneq \Pi\Omega\Pi$ and $\Omega_\parallel = V^\top\Omega V$ and by dropping the higher-order term, we obtain the following Sylvester equation:
\begin{equation}\label{eq:sylvester}
		\Omega_\perp\overline{\eta} - \overline{\eta} \Omega_\parallel = -\Omega V + V \Omega_\parallel \quad \text{for } \overline{\eta}^\top V = 0.
\end{equation}
If $\Omega_\parallel$ is non-singular, notice that any $\overline{\eta}$ solving \eqref{eq:sylvester} satisfies the constraint $\overline{\eta}^\top V = 0$. Equation \eqref{eq:sylvester} is equivalent to Newton's method for finding a root of $F(V) \coloneq \Omega V - V(V^\top\Omega V)$~\cite[Sec.~3.2]{absil2004grassmann_newton}. 

\section{Numerical experiments}\label{sec:numerical_experiments}

In this section, we present numerical experiments to illustrate the performance of the proposed Riemannian optimization algorithms for computing dominant invariant subspaces of skew-symmetric matrices. We compare our methods with other standard methods to compute invariant subspaces. All numerical experiments were obtained on the cluster \href{https://www.ceci-hpc.be/clusters/lemaitre4/}{Lemaitre4} made of 5000 AMD Epyc Genoa cores at 3.7 GHz. We use Julia 1.13.3 with OpenBLAS and double precision.
\subsection{Krylov methods to compute invariant subspaces}
 First-order optimization methods such as Riemannian gradient descent and nonlinear conjugate gradient methods have a per-iteration cost that is comparable to that of the Block Power Method (BPM) \cite{absil2004grassmann_newton}, which is a Krylov-based method producing the following iterations:
\begin{equation}\label{eq:power_method}
	V_{k+1} = \mathrm{qf}(\Omega V_k),\quad \text{for } k=0,1,...
\end{equation}
Under \cref{ass:non_degenerate}, the span of the iterates converges to the dominant invariant subspace of $\Omega$.
The local convergence of the BPM is linear and depends on the spectral gap between the $2r$-th and $(2r+1)$-th eigenvalues of $\Omega$~\cite[Thm.~7.3.1]{golub2013matrix}.

A well-known Krylov method to approximate the dominant invariant subspace is Arnoldi's iteration. In the case of skew-symmetric matrices, the recurrence relation of Arnoldi's iteration is short, it is thus a Lanczos method~\cite{HuangJia2024}. Starting from $v_1\in\mathbb{R}^n$, $\|v_1\|_2 = 1$ and $\alpha_1 v_{r+1} \coloneq \Omega v_1$, $\alpha_1 = \|\Omega v_1\|_2$, the method applies the following iteration for $i=1,2,...r-1$:
\begin{align*}
	\beta_i v_{i+1}&= -\Omega v_{r+i} - \alpha_i v_{i}, \quad \beta_i\geq 0,\quad \|v_{i+1}\|_2 = 1,\\
	\alpha_{i+1} v_{r+i+1} &= \Omega v_{i+1} - \beta_i v_{r+i}, \quad \alpha_{i+1} \geq 0, \quad \|v_{r+i+1}\|_2 = 1.
\end{align*}
Letting $V\coloneq[v_1, v_2, \ldots, v_{2r}]$, we obtain~\cite[Sec.~3.1]{HuangJia2024}
\begin{equation*}
	V^\top \Omega V = \begin{bmatrix}
		0 & -B^\top\\
		B & 0\end{bmatrix},\quad \text{where } B =\left[ \begin{smallmatrix}
		\alpha_1 & \beta_1 & 0 & \cdots & 0\\
		0 & \alpha_2 & \beta_2 & \cdots & 0\\
		\vdots & \ddots & \ddots & \ddots & \vdots\\
		0 & \cdots & 0 & \alpha_{r-1} & \beta_{r-1}\\
		0 & \cdots & 0 & 0 & \alpha_r
	\end{smallmatrix}\right].
\end{equation*}
However, Lanczos's method only approximates the dominant invariant subspace of dimension $2r$. Actually computing the dominant invariant subspace of $\Omega$ requires \emph{restarting}. This is implemented in the Julia package \href{https://arpack.julialinearalgebra.org/stable/}{$\mathtt{Arpack.jl}$}~\cite{lehoucq1998arpack}. In \cref{sec:experiments_second_order}, we compare the Riemannian approach to the method \href{https://arpack.julialinearalgebra.org/stable/eigs/}{$\mathtt{eigs}$}, which implements an implicitly restarted Lanczos method. The method \href{https://arpack.julialinearalgebra.org/stable/eigs/}{$\mathtt{eigs}$} computes the $2r$ eigenvalues of largest modulus of the Hermitian matrix $\mathrm{i}\Omega$ and their corresponding eigenvectors. 

Finally, LOBPCG~\cite{knyazev2001lobpcg} is another performant Krylov method to compute the dominant invariant subspace of a symmetric or Hermitian matrix. Since skew-symmetric matrices admit a Lanczos method and a conjugate gradients method~\cite{Greif09skewcg}, LOBPCG could certainly be adapted to skew-symmetric matrices as well. However, this would require substantial new analysis. Instead, we apply LOBPCG to the Hermitian matrix $\mathrm{i}\Omega$ to find the $2r$ eigenvalues of largest modulus of the Hermitian matrix $\mathrm{i}\Omega$ and their corresponding eigenvectors.

\subsection{Second-order algorithms}\label{sec:experiments_second_order}
We compare the performance of Riemannian trust-region algorithms with \texttt{eigs} and LOBPCG. All Riemannian methods use the polar-based retraction to satisfy the compatibility condition \eqref{eq:compatible_retr}. In particular, we compare
\begin{enumerate}
	\item RTR-tCG applied to $-\overline{f}$ using the quotient geometry of $\mathrm{St/OSp}(n,2r)$ and \eqref{eq:hess} for the Riemannian Hessian $\overline{\mathrm{Hess}f}(V)[\overline{\eta}]$.
	\item RTR-tCG applied to $-\overline{f}$, using the classical geometry of $\mathrm{St}(n,2r)$ and the formula $\mathrm{Hess}\overline{f}(V)[\overline{\eta}] = \mathrm{Proj}_{T_V\mathrm{St}(n,2r)}(\mathrm{Dgrad}\overline{f}(V)[\overline{\eta}])$. This approach ignores the quotient geometry. Consequently, the Riemannian Hessian is positive \emph{semi}definite at minimizers of $-\overline{f}$.
	\item RTR-tCG applied to $-\overline{h}$ using the quotient geometry of $\mathrm{Gr}(n,2r)$ and \eqref{eq:hessian_g} for the Riemannian Hessian, where the higher-order term is ignored.
\end{enumerate}
We compare the methods on $n\times n$ random skew-symmetric matrices whose upper triangular entries are sampled from a standard normal distribution. If the matrix is sparse, $n_\mathrm{nz}\approx 20n$.
We implemented the trust-region methods with the default parameters $\kappa=0.1$ and $\theta=1$ of \href{https://github.com/NicolasBoumal/manopt/tree/master/manopt/solvers/trustregions}{\texttt{Manopt}}~\cite{boumal2014manopt} and \href{https://manoptjl.org/stable/}{\texttt{Manopt.jl}}~\cite{Bergmann2022manoptjl}. 

\begin{figure}[ht]
	\centering
	\includegraphics[width=0.48\textwidth]{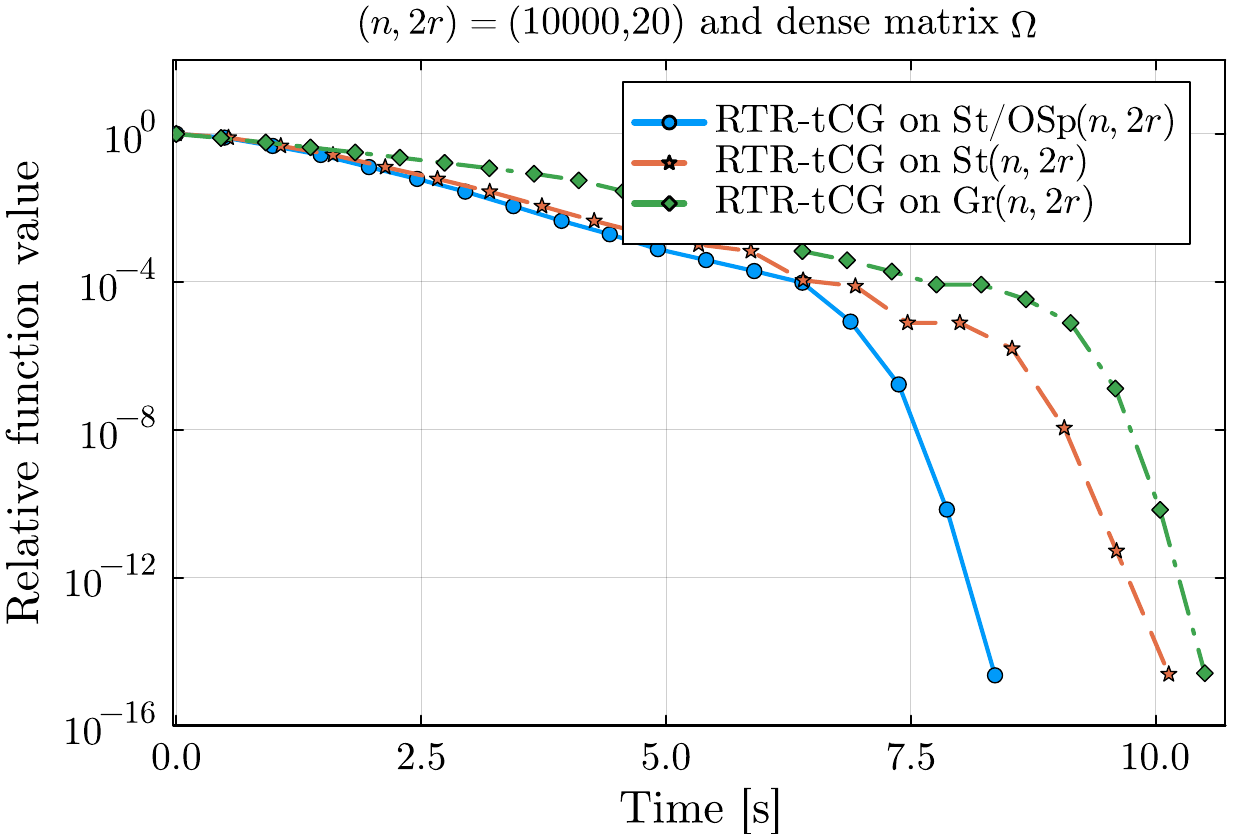}
	\includegraphics[width=0.48\textwidth]{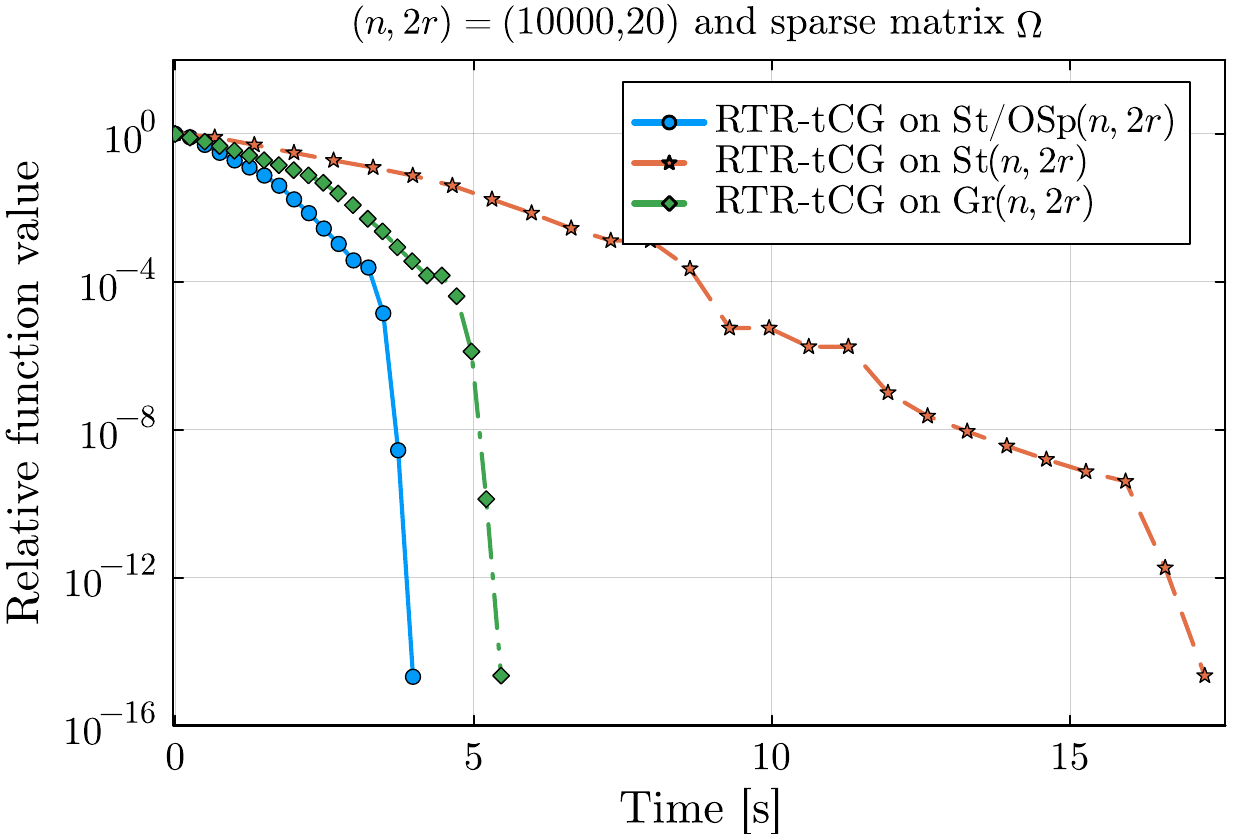}
	\caption{Illustrative comparison of Riemannian trust-region methods for computing the dominant invariant subspace of skew-symmetric matrices. The experiments compare dense (on the left) and sparse (on the right) matrices with $(n,2r) = (10000,20)$ and 64 BLAS threads. The y-axis shows the respective relative functional gap for each method, e.g.,  $(\overline{f}(V_k) - \overline{f}(V^\star))/ \overline{f}(V^\star)$ for $\mathrm{St/OSp}(n,2r)$. The residuals of the outer iterations are marked with dots, and spread evenly between $0$ and the total running time of each method.}
	\label{fig:RTR_tCG}
\end{figure}

\begin{figure}
	\centering
	\includegraphics[width=0.48\textwidth]{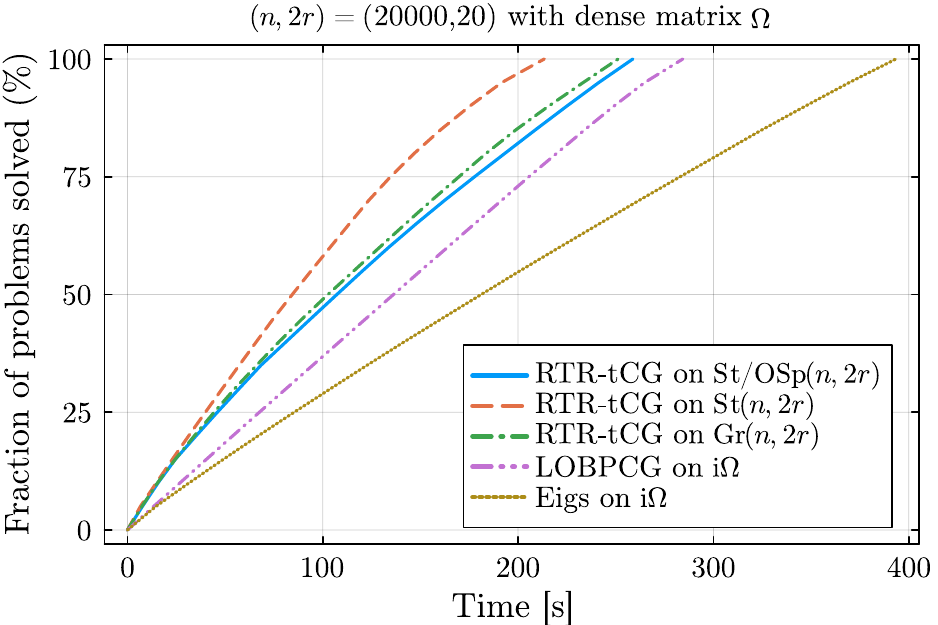}
	\includegraphics[width=0.48\textwidth]{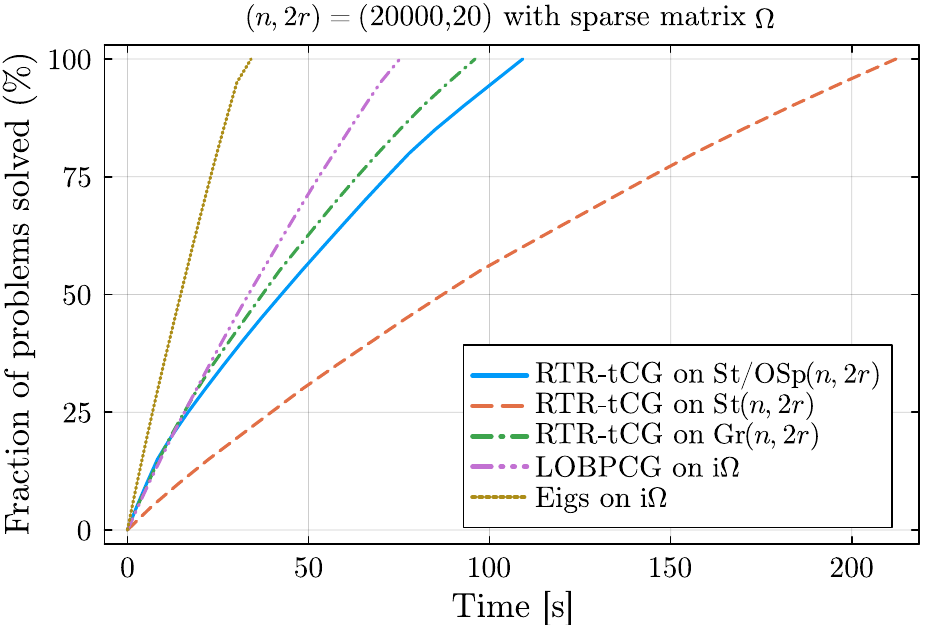}
	\includegraphics[width=0.48\textwidth]{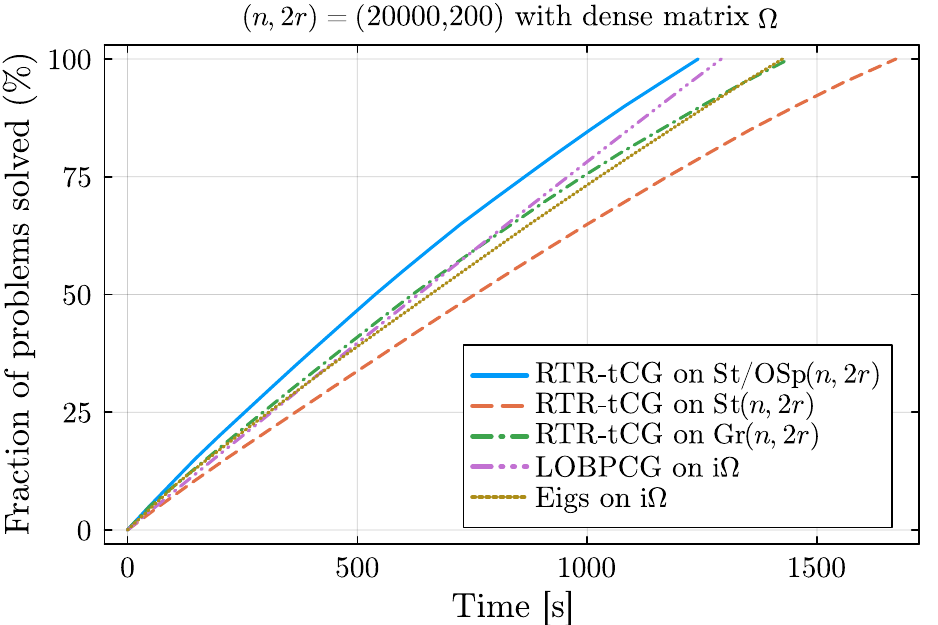}
	\includegraphics[width=0.48\textwidth]{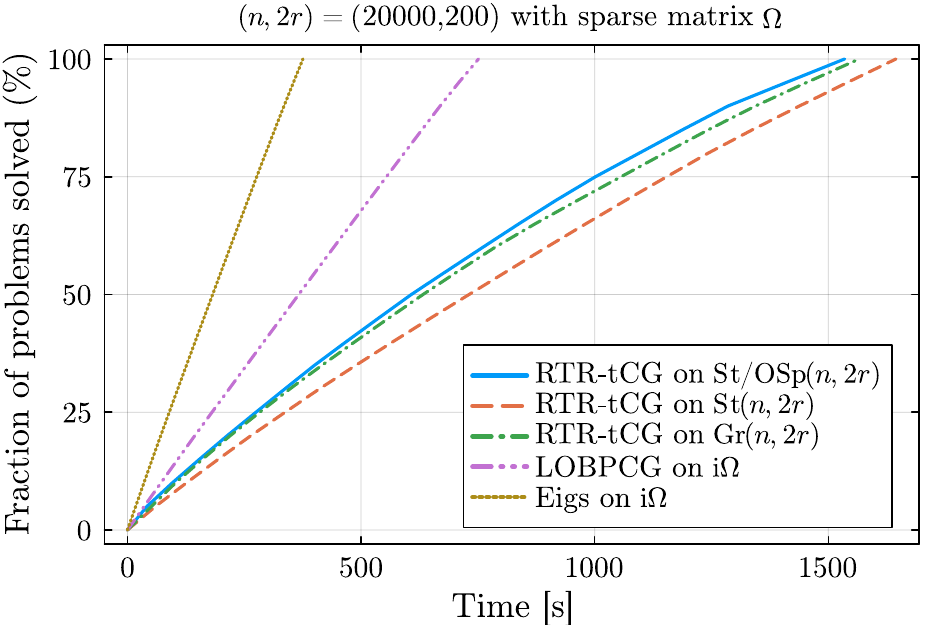}
	\caption{Performance profiles of Riemannian trust-region methods on dense (left) and sparse (right) matrices with $(n,2r) = (20000,20)$ (top) and $(n,2r) = (20000,200)$ (bottom). Each method solves $20$ random instances of the problem. The methods use the stopping criterion $\|\overline{\mathrm{grad}f}(V_k)\|_\mathrm{F}^2 < 10^{-8} \|\overline{\mathrm{grad}f}(V_0)\|_\mathrm{F}^2$ with $\mathrm{St/OSp}(n,2r)$ and, mutatis mutandis, the same criterion for $\mathrm{St}(n,2r)$ and $\mathrm{Gr}(n,2r)$.}
	\label{fig:performance_RTR_tCG}
\end{figure}

An illustrative comparison of the superlinear convergence of the three methods is shown in \cref{fig:RTR_tCG} for dense and sparse matrices with $(n,2r) = (10000,20)$ and 64 BLAS threads. \cref{fig:RTR_tCG} corroborates the results of \cref{fig:performance_RTR_tCG} that ignoring the quotient geometry of $\mathrm{St/OSp}(n,2r)$ leads to a less robust convergence. Indeed, with sparse matrices, the convergence profile of RTR-tCG on $\mathrm{St}(n,2r)$ deteriorates while the two other methods perform similarly on sparse and dense matrices.
The methods are compared statistically using performance profiles in \cref{fig:performance_RTR_tCG}. The profiles display the running times of the methods on 20 random instances of the problem. The running times are sorted and cumulatively summed to create the performance profiles. On dense matrices, the Riemannian methods perform better than \texttt{eigs} and LOBPCG. On sparse matrices, the implementations of \texttt{eigs} and LOBPCG remain more performant. We can also observe that exploiting the quotient geometry of $\mathrm{St/OSp}(n,2r)$ makes the Riemannian methods more robust. Overall, these experiments show that Riemannian trust-region methods are competitive with state-of-the-art Krylov methods for computing dominant invariant subspaces of skew-symmetric matrices.
\subsection{First-order algorithms}\label{sec:experiments_first_order}
We also compare the performance of first-order algorithms for computing invariant subspaces of skew-symmetric matrices.  We consider the following first-order algorithms:
\begin{enumerate}
	\item Riemannian gradient descent (RGD) with Armijo line search (ALS) applied to $-\overline{f}$, using the quotient geometry of $\mathrm{St/OSp}(n,2r)$. Since $\overline{\mathrm{grad}f}(V) = \mathrm{grad}\overline{f}(V)$, the quotient geometry does not affect the Riemannian gradient; it only constrains the applicable retractions.
	\item RGD with ALS applied to $-\overline{h}$, using the quotient geometry of $\mathrm{Gr}(n,2r)$.
	\item Nonlinear Conjugate Gradients (NCG) with ALS and Polak-Ribière (PR) update applied to $-\overline{f}$ using the quotient geometry of $\mathrm{St/OSp}(n,2r)$.
	\item NCG with ALS and PR update applied to $-\overline{f}$ using the classical geometry of $\mathrm{St}(n,2r)$, i.e., ignoring the quotient structure for projections.
	\item NCG with ALS and PR update applied to $-\overline{h}$ using the quotient geometry of $\mathrm{Gr}(n,2r)$.
	\item Block Power Method (BPM) from \eqref{eq:power_method}.
\end{enumerate}

\begin{figure}
	\centering
	\includegraphics[width=0.48\textwidth]{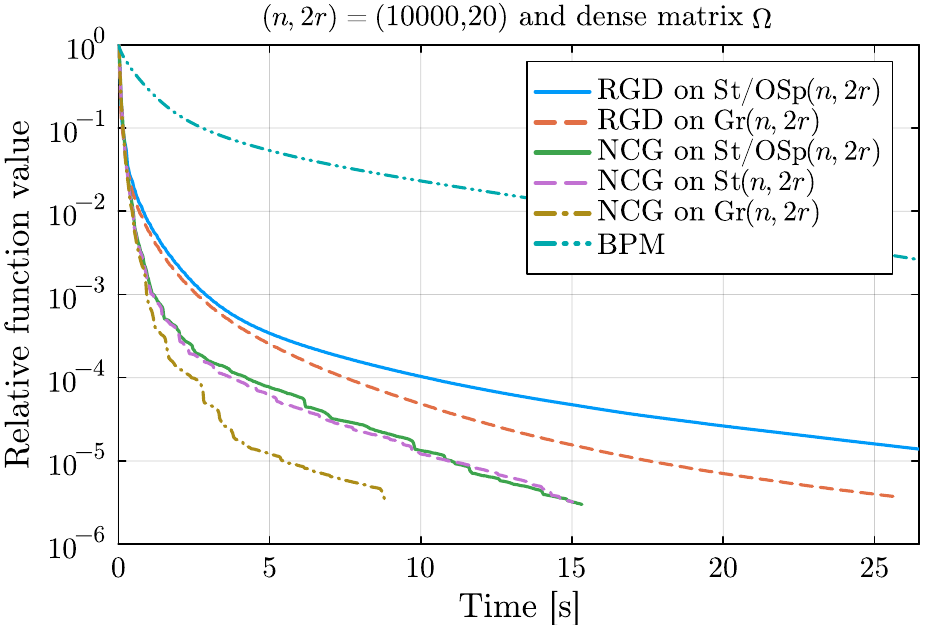}
	\includegraphics[width=0.48\textwidth]{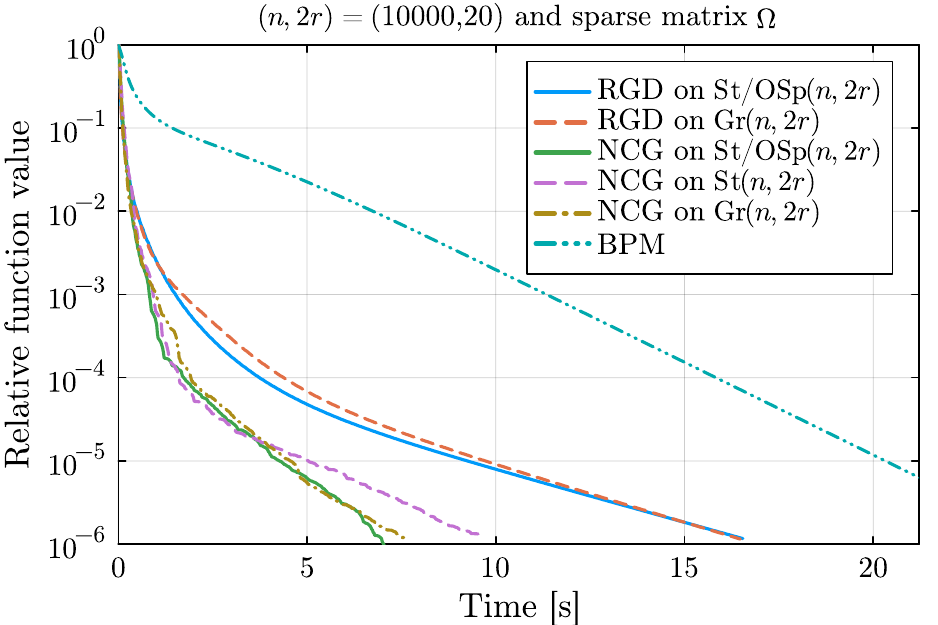}
	\caption{Illustrative convergence curves of first-order algorithms for computing the dominant invariant subspace of dense and sparse random skew-symmetric matrices. The experiments compare Riemannian gradient descent (RGD), Nonlinear Conjugate Gradients (NCG), and the Block Power Method (BPM). We use $\overline{h}$ for the relative functional gap of the BPM.}
	\label{fig:first_order}
\end{figure}

\begin{figure}
	\centering
	\includegraphics[width=0.48\textwidth]{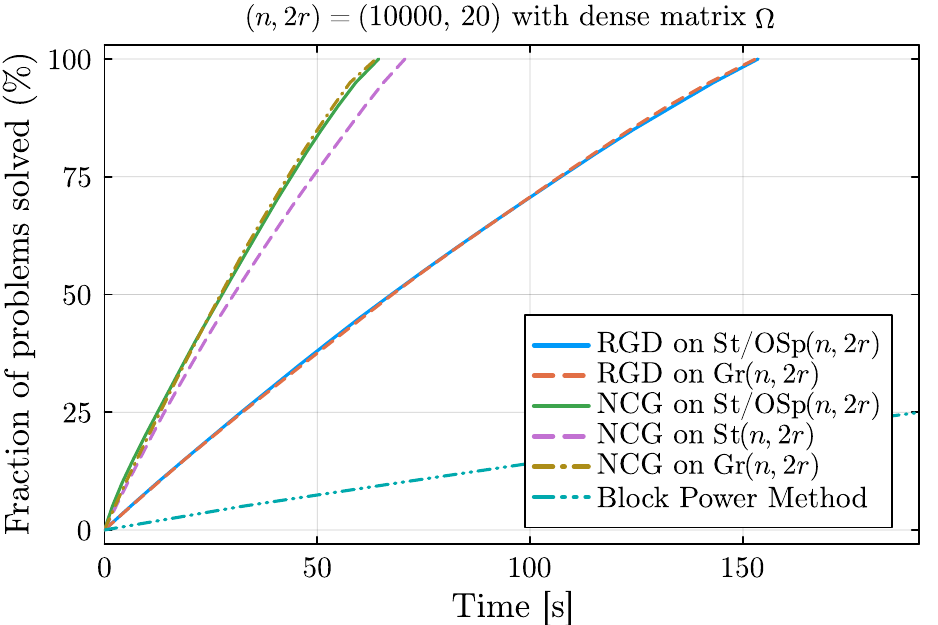}
	\includegraphics[width=0.48\textwidth]{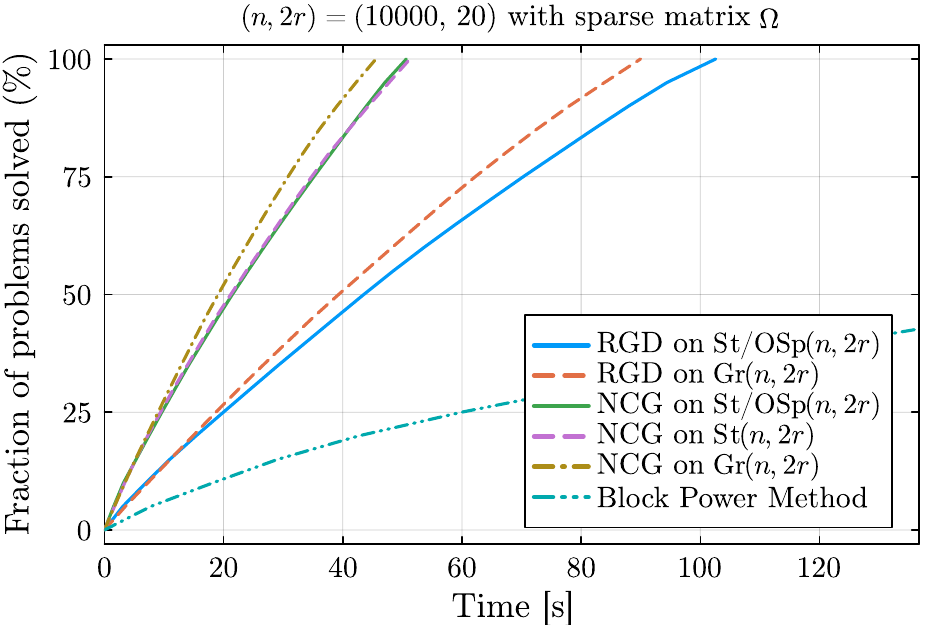}
	\caption{Performance profiles of first-order algorithms on dense (left) and sparse (right) matrices to solve $20$ random instances. The methods use the stopping criterion $\|\overline{\mathrm{grad}f}(V_k)\|_\mathrm{F}^2 < 10^{-6} \|\overline{\mathrm{grad}f}(V_0)\|_\mathrm{F}^2$ with $\mathrm{St/OSp}(n,2r)$ and, mutatis mutandis, the same criterion for $\mathrm{St}(n,2r)$ and $\mathrm{Gr}(n,2r)$. For the BPM, we use the same stopping criterion as for $\mathrm{Gr}(n,2r)$.}
	\label{fig:performance_first_order}
\end{figure}

We give illustrative convergence curves for the relative functional gap in \cref{fig:first_order} and performance profiles in \cref{fig:performance_first_order} with $(n,2r)=(10000,20)$. \cref{fig:performance_first_order} shows that the NCG methods are the best first-order methods for this problem among the tested ones. The three NCG methods perform similarly. The performance of the Block Power Method (BPM) is highly dependent on the spectral gap between the $2r$-th and $(2r+1)$-th eigenvalues of $\Omega$.

\section{Conclusion}
This paper developed a Riemannian optimization framework for computing the dominant invariant subspace of a skew-symmetric matrix without forming a full eigenvalue decomposition. By exploiting the quotient geometry of the Stiefel manifold, we characterized the stationary points and the Riemannian Hessian of the objective function. We also proposed an alternative approach on the Grassmann manifold based on the nuclear norm.

The numerical experiments show that Riemannian trust-region methods are competitive with other methods from numerical linear algebra on dense and sparse problems. Accounting for the quotient geometry makes their performance more robust to changes in the problem structure. These results demonstrate that Riemannian optimization provides an effective approach for computing dominant invariant subspaces of skew-symmetric matrices.

\appendix
\crefalias{section}{appendix} 
\section{Riemannian Newton method on $\mathrm{St/OSp}(n,2r)$}\label{sec:newton_f}
In this section, we provide the Newton equation induced by \eqref{eq:hess}. It becomes a system of matrix equations by considering the decomposition $\overline{\eta} = VA + Y$ with $A\in\mathfrak{osp}(2r)^\perp$ and $Y\in\mathbb{R}^{n\times 2r}$, $Y^\top V=0$. Indeed, consider first $V^\top \overline{\mathrm{Hess}f}(V)[\overline{\eta}] = -V^\top \overline{\mathrm{grad}f}(V)$. The right-hand side of the equation is given by
\begin{align*}
	-2V^\top \overline{\mathrm{grad}f}(V) = 2 \mathrm{skew}(\Omega_\parallel J) = (\Omega_\parallel  + J\Omega_\parallel J)J\eqcolon M_\mathrm{b} J.
\end{align*}
Letting $Z\coloneq -\Omega\overline{\eta} J + \overline{\eta}\mathrm{sym}(\Omega_\parallel J)$, it follows that
$2V^\top \overline{\mathrm{Hess}f}(V)[\overline{\eta}] = \mathrm{skew}(V^\top Z) + J\mathrm{skew}(V^\top Z)J$ where
\begin{align*}
	\mathrm{skew}(V^\top Z) &=\mathrm{skew}\big(A\mathrm{sym}(\Omega_\parallel J)-\Omega_\parallel A J\big) - \mathrm{skew}(V^\top \Omega Y J). 
\end{align*}
Letting $M_\mathrm{a} \coloneq \Omega_\parallel - J\Omega_\parallel J$, and $N(Y)\coloneq \mathrm{skew}(V^\top \Omega Y)$, we obtain
\begin{align*}
	2V^\top \overline{\mathrm{Hess}f}(V)[\overline{\eta}] = -M_\mathrm{a} AJ + A M_\mathrm{a}J + (N(Y) + JN(Y)J)J.
\end{align*}
The first part of the Newton equation for $A$ is then given by
\begin{equation*}
	M_\mathrm{a}A -A M_\mathrm{a} = -M_\mathrm{b} - (N(Y) + JN(Y)J).
\end{equation*}
At a stationary point $V^\star$, we have $N(Y) = 0$ because $V^{\star\top}\Omega Y=0$, and the Newton equation for $A$ is well approximated by
\begin{equation}\label{eq:NewtonA}
	M_\mathrm{a}A -A M_\mathrm{a} = -M_\mathrm{b}.
\end{equation}
Notice that \eqref{eq:NewtonA} has a nonzero kernel, hence it should be solved in the least-squares sense. 
Let $\Pi\coloneq I_n - VV^\top$, the Newton equation for $Y$ is obtained by $\Pi \overline{\mathrm{Hess}f}(V)[\overline{\eta}] = -\Pi \overline{\mathrm{grad}f}(V)$. The right-hand side of the equation is given by $-\Pi \overline{\mathrm{grad}f}(V) = \Pi \Omega V J$. Using \eqref{eq:hess} and the property $\Pi Y = Y$, the left-hand side of the equation becomes
\begin{align*}
	\Pi \overline{\mathrm{Hess}f}(V)[\overline{\eta}] &= -\Pi\Omega (VA+Y)J + Y\mathrm{sym}(\Omega_\parallel J)\\
	&=-\Pi\Omega V A J - \Pi \Omega \Pi Y J + Y M_\mathrm{a}J.
\end{align*}
Finally, letting $\Omega_\perp\coloneq \Pi\Omega\Pi$, the Newton equation for $Y$ is
\begin{equation}\label{eq:NewtonY}
	 \Omega_\perp Y - YM_\mathrm{a} = -\Pi \Omega V (I+A).
\end{equation}
Equation \eqref{eq:NewtonY} involves $A$ but it can be obtained independently from a least-squares solution of \eqref{eq:NewtonA}.

\section{Auxiliary results}
\begin{lemma}\label{lem:polar_variation}
	Let $n\geq 2r$,  $\Omega\in\mathrm{Skew}(n)$ and $V\in\mathrm{St}(n,2r)$. Assume $\Omega_\parallel(V) = V^\top \Omega V$ is invertible and let $\Omega_\parallel(V) = \Theta(V) H(V)$ denote the unique polar decomposition of $\Omega_\parallel(V)$. Then, for all $\overline{\eta}\in T_V\mathrm{St}(n,2r)$, we have
\begin{equation*}
	\mathrm{D}\Theta(V)[\mathrm{D}\Omega_\parallel(V)[\overline{\eta}]] = \Theta(V)K,
\end{equation*}
where $K\in\mathfrak{so}(2r)$ is the unique solution of the Lyapunov equation
\begin{equation*}
	H(V) K + K H(V) = \mathrm{D}\Omega_\parallel(V)[\overline{\eta}]\Theta(V) - \Theta(V)\mathrm{D}\Omega_\parallel(V)[\overline{\eta}].
\end{equation*}
\end{lemma}
\begin{proof}
	Let $\Omega_\parallel(V) = \Theta(V)H(V)$ denote the polar decomposition of $\Omega_\parallel(V)$. By differentiating both sides, we have
	\begin{equation}\label{eq:variations}
		\mathrm{D}\Omega_\parallel(V)[\overline{\eta}] = \mathrm{D}\Theta(V)[\mathrm{D}\Omega_\parallel(V)[\overline{\eta}]] H(V) + \Theta(V)\mathrm{D}H(V)[\mathrm{D}\Omega_\parallel(V)[\overline{\eta}]].
	\end{equation}
	Multiplying both sides of \eqref{eq:variations} by $\Theta(V)^\top$ and taking the skew-symmetric part of the equation, we obtain
	\begin{equation*}
		\Theta(V)^\top \mathrm{D}\Omega_\parallel(V)[\overline{\eta}] - \mathrm{D}\Omega_\parallel(V)[\overline{\eta}]^\top \Theta(V)  = K H(V) - H(V) K^\top,
	\end{equation*}
	where $K \coloneq \Theta(V)^\top \mathrm{D}\Theta(V)[\mathrm{D}\Omega_\parallel(V)[\overline{\eta}]] \in \mathfrak{so}(2r)$.
	Since $H(V)$ is symmetric positive definite, the Lyapunov equation has a unique solution for $K$.
\end{proof}

\end{document}